\documentclass[11pt, reqno]{amsart}
\usepackage{amsmath, amsthm, amscd, amsfonts, amssymb, graphicx, color, mathrsfs,enumitem}
 \usepackage{multirow}
\usepackage[all]{xy}
\usepackage{slashed}

\usepackage{tkz-euclide}
\usetikzlibrary{patterns}
\usepackage[pagebackref]{hyperref}
\usepackage{soul}
\usepackage{cancel}
\usepackage[normalem]{ulem}
\usepackage{mathtools}

\usepackage{xcolor}

\newtheorem{theorem}{Theorem}[section]
\newtheorem{lemma}[theorem]{Lemma}

\theoremstyle{definition}
\newtheorem{definition}[theorem]{Definition}

\theoremstyle{remark}
\newtheorem{remark}[theorem]{Remark}  
\numberwithin{equation}{section}
\DeclareMathOperator\supp{supp}

\newcommand{\R}{\mathbb R}

\newcommand{\di}{\, \mathrm{d}}

\begin{document}
\setcounter{page}{1}

\title[ Semilinear Parabolic Grushin Equations with Space-Time-Dependent Forcing Terms]{Global Existence for Semilinear Parabolic Grushin Equations with Space-Time-Dependent Forcing Terms}

\author[V. Kumar]{Vishvesh Kumar}
\address{
Vishvesh Kumar
  \endgraf
  Department of Mathematical Sciences
  \endgraf
Indian Institute of Technology (BHU)
  \endgraf
Varanasi-221 005, India
\endgraf
   {\it E-mail address} {\rm  vishvesh.mat@iitbhu.ac.in/ vishveshmishra@gmail.com}
  }

\author[R. Pathak]{Rohit Pathak}
\address{
  Rohit Pathak:
  \endgraf
  Department of Mathematics, Institute of Science
  \endgraf
  Banaras Hindu University
  \endgraf
   Varanasi-221 005, India
  \endgraf
   {\it E-mail address} {\rm  rohitpathak@bhu.ac.in}
  }

  \author[A. Pathak]{Ashish Pathak}
\address{
  Ashish Pathak:
  \endgraf
  Department of Mathematics, Institute of Science
  \endgraf
  Banaras Hindu University
  \endgraf
   Varanasi-221 005, India
   \endgraf
  {\it E-mail address} {\rm  ashishpathak@bhu.ac.in}
  }


\date{\today}
\thanks{Corresponding author: Rohit Pathak, email:rohitpathak@bhu.ac.in}
\begin{abstract}
In this paper, we consider the global existence and blow-up phenomena for sign-changing solutions of the semilinear heat equation associated with the Grushin operator, $\partial_t u=\Delta_G u+|u|^m+t^\theta h(x,y),$ in $(0,T)\times\mathbb{R}^{K+n},$ where $Q=K+2n\geq3$ represents the homogeneous dimension, $m>1$, $\theta>-1$, and $\theta\neq0$. The distinctive feature of this work lies in the inclusion of a time- and space-dependent forcing term $t^\theta h(x,y)$ in the Grushin operator framework. We determine the critical exponent
$m^*(\theta)=\frac{Q-2\theta}{Q-2-2\theta}$
for $-1<\theta<0$, while $m^*(\theta)=+\infty$ for $
\theta>0$, which serves as the threshold separating the blow-up and global existence regimes. Due to the forcing term, the critical exponent $m^*(\theta)$ exhibits a discontinuity at $\theta=0$. We also show that, for $\theta>0$, blow-up occurs whenever $h$ is positive somewhere, regardless of its total mass, and we establish blow-up for zero-mass forcing terms when $-1<\theta<0$ and $1<m<m_0(\theta)$, for an explicit threshold $m_0(\theta)<m^*(\theta)$.
\end{abstract}
\maketitle
\allowdisplaybreaks
\section{Introduction}
Fujita \cite{Fujita}  considered the following Cauchy problem
\[
\partial_t u=\Delta u+u^{p}\quad\text{in }(0,\infty)\times\mathbb{R}^N,\qquad u(0)=u_0\ge 0,\qquad p>1,
\]
and proved that, with
\[
p_F:=1+\frac{2}{N},
\]
every nontrivial solution blows up in finite time if $1<p<p_F$, whereas global solutions exist for small data if $p>p_F$. The critical case $p=p_F$ also belongs to the blow-up regime \cite{AW, HA, KO, S}. The value of $p_F$ is dictated by scaling: if $u$ is a solution, so is
\[
u_\lambda(t,x)=\lambda^{\frac{2}{p-1}}u(\lambda^{2}t,\lambda x),\qquad \lambda>0,
\]
and $\|u_\lambda(0)\|_{L^q}=\|u_0\|_{L^q}$ precisely for $q=m:=\frac{N(p-1)}{2}$. Thus $p=p_F$ if and only if $m=1$, that is, the scale-invariant space is $L^1(\mathbb{R}^N)$, whose norm is conserved by the heat flow for nonnegative data. Weissler \cite{W} showed that for $p>p_F$ (equivalently $m>1$) the problem admits a global solution whenever $\|u_0\|_{L^{m}(\mathbb{R}^N)}$ is sufficiently small.

Later, Bandle, Levine and Zhang \cite{BLZ} considered
\[
\partial_t u=\Delta u+|u|^{p}+w(x)\quad\text{in }(0,\infty)\times\mathbb{R}^N,\qquad N\ge3 ,
\]
and showed that the critical exponent becomes
\[
p^*=\frac{N}{N-2}\ \ (>p_F).
\]
More precisely, if $1<p<p^*$ and $\int_{\mathbb{R}^N}w\,dx>0$, no global solution exists, while for $p>p^*$ and $w$ decaying suitably at infinity, global solutions exist for small data; the case $p=p^*$ is blow-up under additional sign and decay conditions. 
Related results were obtained by Zhang \cite{Zhang} on Riemannian manifolds with nonnegative Ricci curvature, by Pinsky \cite{Pinsky} for $u_t=\Delta u+a(x)u^p+\lambda\phi$, and by Jleli and Samet \cite{JS} for a nonlocal-in-time problem in exterior domains; see also \cite{AAAAM}. The zero-mass case $\int w=0$, left open in \cite{BLZ}, was recently settled by Jleli and Samet \cite{JS26}, who showed that the threshold is still $\frac{N}{N-2}$.

In \cite{JKS} Jleli, Kawakami and Samet  introduced a forcing term depending on both time and space,
\[
\partial_t u=\Delta u+|u|^{p}+t^{\sigma}w(x),\qquad \sigma>-1,\ \sigma\neq0,
\]
and proved that the critical exponent is
\[
p^*(\sigma)=
\begin{cases}
\dfrac{N-2\sigma}{N-2-2\sigma}, & -1<\sigma<0,\\[8pt]
\infty, & \sigma>0 .
\end{cases}
\]
Since $p^*(\sigma)\to\frac{N}{N-2}$ as $\sigma\to0^-$ while $p^*(\sigma)=\infty$ for $\sigma>0$, the critical exponent is discontinuous at $\sigma=0$.

Replacing $-\Delta$ by an operator $\mathcal{L}$ changes the critical exponents in a way that is governed by the order of $\mathcal{L}$ and by the dimension of the underlying space. For the fractional Laplacian $(-\Delta)^s$, $s\in(0,1)$, the Fujita exponent is $1+\frac{2s}{N}$ \cite{S, GK}, and in the presence of a forcing term $w(x)$ with $\int w>0$ it becomes $\frac{N}{N-2s}$, $N>2s$ \cite{WZ, KT25}; Hardy--H\'enon type equations with spatial--temporal forcing, including fractional diffusion, are treated in \cite{Majdoub23}, and more general nonlocal parabolic equations with forcing in \cite{BBM26}. For the space--time fractional equation $\partial_t^{\alpha}u+(-\Delta)^{s}u=|u|^{p}+t^{\sigma}w(x)$ with a Caputo derivative of order $\alpha\in(0,1)$, Ben Belgacem and Majdoub \cite{BBMfrac} identified the critical exponent
\[
\frac{N\alpha-2s\sigma}{N\alpha-2s(\alpha+\sigma)},\qquad -\alpha<\sigma<0,
\]
which reduces to $p^*(\sigma)$ of \cite{JKS} for $\alpha=s=1$; the unforced problem goes back to Kirane, Laskri and Tatar \cite{KLT}. For the mixed local--nonlocal operator
\[
\mathcal{L}_{a,b}=-a\Delta+b(-\Delta)^{s},\qquad a,b>0,\ s\in(0,1),
\]
whose symbol $a|\xi|^{2}+b|\xi|^{2s}$ is dominated by $b|\xi|^{2s}$ as $|\xi|\to0$, the large-time behaviour is that of the fractional part: the Fujita exponent is $1+\frac{2s}{N}$ \cite{BPV, DPF, KT25b}, and with a forcing term $w(x)$ the critical exponent is $\frac{N}{N-2s}$ \cite{KT25, KM26}. Forcing terms of the form $t^{\varrho}w(x)$ for mixed operators were studied in \cite{BBMmixed}, and forcing terms with regularly varying spatial mass, including the fractional case, in \cite{KM26}.

In sub-Riemannian settings the Euclidean dimension is replaced by the homogeneous dimension $Q$. On the Heisenberg group $\mathbb{H}^N$ (with $Q=2N+2$) the Fujita exponent for the sub-Laplacian is $1+\frac{2}{Q}$ \cite{Pascucci}, the forced problem has critical exponent $\frac{Q}{Q-2}$ \cite{BRT}, lifespan estimates for local-in-time solutions were obtained by Georgiev and Palmieri \cite{GP}, and for the fractional sub-Laplacian $(-\Delta_{\mathbb{H}^N})^{s}$ with forcing the critical exponent is $\frac{Q}{Q-2s}$ \cite{OS25}. Suragan and Talwar \cite{ST24} subsequently proved that $\frac{Q}{Q-2}$ is the critical exponent of the forced problem on an arbitrary stratified Lie group of homogeneous dimension $Q$, with nonexistence for $1<p\le\frac{Q}{Q-2}$ and global existence for $p>\frac{Q}{Q-2}$. Beyond the group setting, the same authors \cite{ST22} studied the forced problem for general sums of squares of vector fields, obtaining a local theory in $C_0$ together with nonexistence results for several explicit families of H\"ormander vector fields, among them the two-dimensional Grushin-type operators $\partial_{x_1}^2+x_1^{2\kappa}\partial_{x_2}^2$, for which no global solution exists when $1<p<\frac{\kappa+2}{\kappa}$. For the unforced problem, Chatzakou, Kassymov and Ruzhansky \cite{CKR} identified $1+\frac{2}{Q}$ as the Fujita exponent for every sum of squares of homogeneous H\"ormander vector fields with homogeneous dimension $Q$, a class which contains the Grushin operator. 

\medskip

For $(x,y)\in\mathbb{R}^{K}\times\mathbb{R}^{n}$, $K,n\ge1$, consider the vector fields
\[
X_i=\partial_{x_i}\ (1\le i\le K),\qquad Y_{ij}=x_i\,\partial_{y_j}\ (1\le i\le K,\ 1\le j\le n),
\]
and the associated Grushin operator
\[
\Delta_{\mathcal{G}}=\frac12\Big(\sum_{i=1}^{K}X_i^{2}+\sum_{i=1}^{K}\sum_{j=1}^{n}Y_{ij}^{2}\Big)=\frac12\big(\Delta_x+|x|^{2}\Delta_y\big).
\]
Since $[X_i,Y_{ij}]=\partial_{y_j}$, these fields satisfy H\"ormander's rank condition at step two, so $\Delta_{\mathcal{G}}$ is hypoelliptic \cite{Hormander, Grushin}, although it is not elliptic on the plane $\{x=0\}$. The operator is homogeneous of degree two with respect to the anisotropic dilations
\[
\delta_\lambda(x,y)=(\lambda x,\lambda^{2}y),\qquad \Delta_{\mathcal{G}}(f\circ\delta_\lambda)=\lambda^{2}(\Delta_{\mathcal{G}}f)\circ\delta_\lambda,\qquad d(\delta_\lambda z)=\lambda^{Q}\,dz,
\]
where $Q=K+2n$ is the homogeneous dimension. Grushin-type operators and the more general $\Delta_\lambda$-Laplacians have been studied from many points of view: semilinear elliptic problems \cite{KL, KL2018}, Liouville theorems \cite{DL}, fundamental solutions of higher-step Grushin operators \cite{BFI}, spectral stability \cite{LLM}, and critical Br\'ezis--Nirenberg problems \cite{AGLT}. For the parabolic problem, Oliveira and Viana \cite{OV25, OV26} computed the Grushin heat kernel explicitly and established, for the associated semigroup $\mathcal{G}_s(t)$, the smoothing estimate
\[
\|\mathcal{G}_s(t)f\|_{L^{r}(\mathbb{R}^{K+n})}\le C\,t^{-\frac{Q}{2}\left(\frac1q-\frac1r\right)}\|f\|_{L^{q}(\mathbb{R}^{K+n})},\qquad 1\le q\le r\le\infty,
\]
together with a mild-solution theory (existence, uniqueness, continuous dependence, blow-up alternative and small-data global existence) for the semilinear Grushin heat equation with a power-type nonlinearity. Earlier, for $K=n=1$, Lv, Wei and Xie \cite{LWX} derived sufficient conditions for global existence and for finite-time blow-up. Kogoj, Lima and Viana \cite{KLV} extended the theory of \cite{OV25, OV26} to initial data in Marcinkiewicz spaces, including the critical space $L^{\frac{Q(m-1)}{2},\infty}(\mathbb{R}^{K+n})$, and constructed self-similar solutions, while Fino and Viana \cite{FV25, FV26} studied Grushin heat equations with mixed nonlinear memory and reaction terms, proving local and global solvability and identifying Fujita-type critical exponents by the test function method. On the linear side, Garofalo and Tralli \cite{GT} identified the explicit kernel as the fundamental solution of the Grushin heat equation, and Biagi and Bramanti \cite{BiBr} established global two-sided Gaussian bounds for heat kernels of homogeneous sums of squares, a class which includes $\Delta_{\mathcal{G}}$.

For the Grushin operator with a time-independent forcing term, namely
\[
\partial_t u=\Delta_{\mathcal{G}}u+|u|^{p}+f(x,y)\quad\text{in }(0,\infty)\times\mathbb{R}^{K+n},
\]
Kumar \cite{BK} recently showed that the critical exponent is $\frac{Q}{Q-2}$: if $\int f>0$, no global weak solution exists for $1<p\le\frac{Q}{Q-2}$, the critical case included; the same nonexistence holds for nontrivial forcing terms of vanishing total mass; and for $p>\frac{Q}{Q-2}$ global nonnegative mild solutions exist under weighted smallness assumptions on the data or under a stationary supersolution condition. They also obtained upper bounds for the lifespan of local solutions. 

\medskip

Motivated by \cite{JKS} and \cite{BK}, and by the developments above, we consider the Cauchy problem
\begin{equation}
\label{eq:1.1}
\left\{
\begin{array}{ll}
\displaystyle{\partial_t u =\Delta_{\mathcal{G}} u + |u|^m + t^\theta h(x,y)} 
&\mbox{in} \quad (0,T)\times \mathbb{R}^{K+n},
\vspace{5pt}
\\
u(0,x,y)= u_0(x,y) 
&\mbox{in} \quad\mathbb{R}^{K+n},
\end{array}
\right.
\end{equation}
where $\Delta_\mathcal{G} = \dfrac{1}{2}\left(\Delta_{x}+|x|^2\Delta_{y}\right)$, $m>1$, $\theta>-1$, $\theta\ne 0$ and $h\not\equiv 0$, with $(x,y) \in \mathbb R^{K+n}$, $K \geq 1$, $n \geq 1$ and $Q = K+2n$. Using scaling, one predicts the threshold
\[
m^{*}(\theta)=\frac{Q-2\theta}{Q-2-2\theta}\quad(-1<\theta<0),\qquad m^*(\theta)=\infty\quad(\theta>0),
\]
and the scale-invariant exponents $d=\frac{Q(m-1)}{2}$ and $k=\frac{d}{m(\theta+1)-\theta}$, which are exactly those appearing in \eqref{eq:1.5}. Note that $m^*(\theta)\to\frac{Q}{Q-2}$ as $\theta\to0^-$, the critical exponent of the time-independent problem studied in \cite{BK}. We prove that this prediction is correct: we develop the local theory of \eqref{eq:1.1}, prove finite-time blow-up for $1<m<m^*(\theta)$ when $-1<\theta<0$ and $\int h>0$, and for every $m>1$ when $\theta>0$ and $h$ is positive somewhere, and establish global existence for small data when $m\ge m^*(\theta)$ and $-1<\theta<0$. In particular, the anisotropic geometry of $\Delta_{\mathcal{G}}$ enters the critical behaviour only through the homogeneous dimension $Q$, and the discontinuity of the critical exponent at $\theta=0$ observed in \cite{JKS} persists in this degenerate setting.

\medskip

Critical exponents for semilinear heat equations with a forcing term have recently been studied for sub-Laplacians on the Heisenberg group \cite{BRT, OS25} and on stratified Lie groups \cite{ST24}, where the forcing depends only on the space variable, and the case of a forcing term $t^\theta h(x)$ depending on both time and space was treated for the classical Laplacian in \cite{JKS}. For the Grushin operator, the time-independent forced problem ($\theta=0$) was treated in \cite{ST22, BK}, where $\frac{Q}{Q-2}$ is shown to be critical. 
To the best of our knowledge, this is the first work determining the critical exponent for a semilinear Grushin heat equation with a forcing term depending on both time and space; the time-independent case $\theta=0$ was treated in \cite{ST22} for $K=n=1$ and in \cite{BK} in arbitrary dimensions. Our main contributions are the following.
\begin{itemize}
\item[(a)] \emph{A sharp threshold governed by $Q$.} For $-1<\theta<0$ the critical exponent is $m^*(\theta)=\frac{Q-2\theta}{Q-2-2\theta}$, determined by the homogeneous dimension $Q=K+2n$ rather than by $K+n$; hence it is strictly smaller than the exponent of \cite{JKS} for the Laplacian on $\mathbb{R}^{K+n}$. Since $m^*(\theta)\to\frac{Q}{Q-2}$ as $\theta\to0^-$, the exponent of \cite{BK}, while $m^*(\theta)=\infty$ for $\theta>0$, the discontinuity at $\theta=0$ observed in \cite{JKS} persists in this degenerate setting. As $\Delta_{\mathcal G}$ is not the sub-Laplacian of a Lie group, the proofs rely directly on the explicit heat kernel, its $L^q$--$L^r$ estimates \cite{OV25,OV26} and the anisotropic dilations.
 
\item[(b)] \emph{The critical case.} The case $m=m^*(\theta)$ belongs to the global existence regime, and smallness of $h$ is then required only in $L^1(\mathbb{R}^{K+n})$, even when $\int h>0$. This contrasts with the case $\theta=0$, where $\frac{Q}{Q-2}$ belongs to the blow-up regime \cite{BK}.
 
\item[(c)] \emph{Beyond positive total mass.} For $\theta>0$, blow-up occurs for every $m>1$ as soon as $h$ is positive somewhere. For $-1<\theta<0$ and forcing terms of zero total mass, we prove blow-up for $1<m<m_0(\theta)$, with $m_0(\theta)\to\frac{Q}{Q-2}$ as $\theta\to0^-$, in agreement with \cite{BK, JS26}.
\end{itemize}

The Cauchy problem associated with \eqref{eq:1.1} admits the following mild formulation via the Duhamel principle. More precisely, in the appropriate function-space setting, a mild solution satisfies
\begin{equation}
\label{eq:1.2}
u(t)=\mathcal{G}_s(t) u_0+\int_0^t \mathcal{G}_s(t- \xi) \left(|u(\xi)|^m+\xi^\theta h\right)\,d \xi,\quad 0\le t\le  T,
\end{equation}
where $\mathcal{G}_s(t)$ denotes the semigroup related to the Grushin operator on $\mathbb{R}^{K+n}$.


We now state the main results of the paper.

\begin{theorem}[Local Existence]\label{Proposition:2.1}
Let $K,n\geq1$, $m>1$, and $\theta\in(-1,\infty)\setminus\{0\}$. Assume that $
h\in C_0^\alpha(\mathbb{R}^{K+n}) \quad\text{and}\quad u_0\in C_0(\mathbb{R}^{K+n})
$
for some $\alpha\in(0,1)$. Then the following properties hold.

\begin{itemize}
\item[(i)]
There is a finite and positive time $T$ for which the integral problem \eqref{eq:1.2} admits exactly one mild solution $u\in C([0,T],C_0(\mathbb{R}^{K+n})).
$

\vspace{3pt}

\item[(ii)]
The local solution can be continued uniquely up to a maximal time $T_{\mathrm{ext}}\in(0,\infty]$. More precisely, $u\in C([0,T_{\mathrm{ext}}),C_0(\mathbb{R}^{K+n}))
$ is the unique mild solution of \eqref{eq:1.2} on its maximal interval of existence. If $T_{\mathrm{ext}}$ is finite, then the solution necessarily becomes unbounded in the sense that $\lim_{t\to T_{\mathrm{ext}}^{-}}
\|u(t)\|_{L^\infty(\mathbb R^{K+n})}
=\infty.
$

\vspace{3pt}

\item[(iii)]
Moreover, if $u_0,h\in L^r(\mathbb{R}^{K+n})
$ for some $r \in [1,\infty)$, then the maximal solution also enjoys the regularity
$$
u\in
C([0,T_{\mathrm{ext}}),C_0(\mathbb{R}^{K+n}))
\cap
C([0,T_{\mathrm{ext}}),L^r(\mathbb{R}^{K+n})).
$$

\end{itemize}
\end{theorem}

For the local existence analysis, we first express the Cauchy problem in Duhamel form and introduce an appropriate fixed-point mapping. The $L^q-L^r$ bounds associated with the Grushin heat semigroup allow us to verify that this mapping is contractive on a suitably short time interval. The Banach fixed-point theorem therefore provides a unique local mild solution. This solution can subsequently be continued up to a maximal interval, on which we derive the corresponding blow-up alternative if the maximal time is finite. In addition, assuming suitable $L^r(\mathbb{R}^{K+n})$ regularity of the initial datum and the forcing term, we establish the continuity of the solution with values in $L^r(\mathbb{R}^{K+n})$.

\begin{theorem}[Blow-up of solutions]\label{Theorem:1.1}
Let $K\ge1, n\ge1$, $\theta\in(-1,\infty)\setminus\{0\}$ and $m>1$, and let $h\in C_0^\alpha(\mathbb{R}^{K+n})$ for some $\alpha\in(0,1)$.
We then obtain the following result.

\begin{itemize}
\item[(i)] 
Let $\theta\in(-1,0)$, $h\in L^1(\mathbb{R}^{K+n})$,
\begin{equation}
\label{eq:1.3}
1<m<\frac{Q-2\theta}{Q-2-2\theta}
\end{equation}
and $\int_{\mathbb{R}^{K+n}} h(x,y)\,dxdy>0$.
Then, for each \(u_0\in C_0(\mathbb{R}^{K+n})\), the corresponding solution of \eqref{eq:1.2} blows up in finite time, i.e. $T_{\mathrm{ext}}<\infty$.

\item[(ii)]
Let $ \theta>0$ and assume that $h^+=\max\{h,0\}\not\equiv0$, i.e. $h(z_0)>0$ for some $z_0\in\mathbb{R}^{K+n}$. Then, for every $m>1$ and each \(u_0\in C_0(\mathbb{R}^{K+n})\), the corresponding solution of \eqref{eq:1.2} blows up in finite time, i.e. $T_{\mathrm{ext}}<\infty$.

 \end{itemize}
\end{theorem}

\begin{remark}\label{rem:theta-positive}
Part~(ii) requires neither $h\in L^1(\mathbb{R}^{K+n})$ nor any condition on the total mass of $h$: for $\theta>0$, blow-up occurs for every $m>1$ whenever $h$ is positive somewhere, in particular when $\int h>0$, when $\int h=0$ (with $h\not\equiv0$), and even when $\int h<0$, provided $h^+\not\equiv0$.
\end{remark}

For $-1<\theta<0$ the positivity of the total mass in Theorem~\ref{Theorem:1.1}~(i) cannot simply be dropped from the proof, because the large-scale cut-off argument only sees $\int h$. Following an idea of Jleli and Samet \cite{JS26}, who treated the zero-mass case for the Laplacian with a time-independent forcing term, we obtain the following result in the zero-mass case. Let
\begin{equation}\label{eq:P}
\begin{aligned}
P_\theta(m) &:= 2\theta m^2-(Q+2\theta-2)m+Q,\\
m_0(\theta) &:= \frac{\sqrt{(Q+2\theta-2)^2-8\theta Q}
-(Q+2\theta-2)}{4|\theta|}, -1<\theta<0.
\end{aligned}
\end{equation}
Since $\theta<0$, $P_\theta$ is a concave quadratic polynomial with $P_\theta(1)=2>0$, and $m_0(\theta)$ is its unique root in $(1,\infty)$; moreover $P_\theta(m^*(\theta))<0$ by Lemma~\ref{Lemma:4.1} below, so that
$$
1<m_0(\theta)<m^*(\theta),\qquad \lim_{\theta\to0^-}m_0(\theta)=\frac{Q}{Q-2},
$$
and $P_\theta(m)>0$ if and only if $1<m<m_0(\theta)$ (among $m>1$).

\begin{theorem}[Blow-up for zero-mass forcing]\label{Theorem:zeromass}
Let $K\ge1, n\ge1$, $\theta\in(-1,0)$, and let $h\in C_0^\alpha(\mathbb{R}^{K+n})$ for some $\alpha\in(0,1)$ have compact support, with
$$
h\not\equiv0\qquad\text{and}\qquad\int_{\mathbb{R}^{K+n}}h(x,y)\,dx\,dy=0 .
$$
If $1<m<m_0(\theta)$, then for each $u_0\in C_0(\mathbb{R}^{K+n})$ the corresponding solution of \eqref{eq:1.2} blows up in finite time, i.e. $T_{\mathrm{ext}}<\infty$.
\end{theorem}

\begin{remark}\label{rem:zeromass}
{\rm(i)} The compact support assumption can be replaced by a decay condition: the proof applies, with only notational changes, whenever $h\in L^1(\mathbb{R}^{K+n})$ satisfies $\int_{\{\rho(z)>R\}}|h|\,dz\le CR^{-a}$ for all $R\ge1$ with
$a>\frac{Q|\theta|(m-1)}{m/(m-1)+\theta m}$.
\newline
{\rm(ii)} As $\theta\to0^-$, the threshold $m_0(\theta)$ tends to $\frac{Q}{Q-2}$, which is the Grushin analogue of the threshold obtained in \cite{JS26} for the zero-mass problem with $\theta=0$ and the Laplacian, and coincides with the zero-mass threshold for the time-independent Grushin problem in \cite{BK}. For $-1<\theta<0$ the range $m_0(\theta)\le m<m^*(\theta)$ in the zero-mass case remains open; we note that the same polynomial $P_\theta$ governs the nonemptiness of the interval of admissible exponents in the proof of Theorem~\ref{Theorem:1.2} (cf.\ \eqref{eq:4.1}).

\end{remark}

The proof of the blow-up result relies on a test-function method adapted from the approach of Mitidieri and Pohozaev \cite{MP}. We introduce suitable space-time cutoff functions and use them as test functions in the weak formulation of the equation. After integration by parts and appropriate estimates, we derive an inequality that cannot be satisfied as $T\to\infty$ in the subcritical regime, which rules out the existence of global solutions. The anisotropic geometry of the Grushin operator enters the argument through the corresponding space-time scaling and the homogeneous dimension $Q$.

\begin{theorem}[Global Existence]\label{Theorem:1.2}
Let $K\ge1, n\ge1$, $\theta \in (-1, 0)$ and $m>1$.
Assume $h\in C_0^\alpha(\mathbb{R}^{K+n})\cap L^1(\mathbb{R}^{K+n})$ for some $\alpha\in(0,1)$.

Assume
\begin{equation}
\label{eq:1.4}
m\ge \frac{Q-2\theta}{Q-2-2\theta}.
\end{equation}
Put
\begin{equation}
\label{eq:1.5}
d=\frac{Q(m-1)}{2}, \quad  
k=\frac{d}{m(\theta+1)-\theta}.
\end{equation}
Then, for each $u_0\in C_0(\mathbb R^{K+n})\cap L^d(\mathbb{R}^{K+n})$ and  $h$ such that $\|u_0\|_{L^d(\mathbb{R}^{K+n})}+\|h\|_{L^k(\mathbb{R}^{K+n})}$ being sufficiently small, 
the corresponding solution u to \eqref{eq:1.2} exists globally in time.
\end{theorem}

To prove the Global Existence theorem, we reformulate the problem as a Duhamel integral equation and apply the Banach contraction principle in a suitable time-weighted $L^q$ space. The $L^p$--$L^q$ estimates for the Grushin heat semigroup, together with appropriate Beta-function estimates for the resulting singular time integrals, yield a global mild solution for sufficiently small initial data and forcing term. Finally, a bootstrap argument is used to successively improve the spatial integrability of the solution, which allows us to establish the required global continuity in $C([0,\infty),C_0(\mathbb{R}^{K+n}))$.

\begin{remark}\label{Remark:1.1}
{\rm(i)} Theorems~\ref{Theorem:1.1} and \ref{Theorem:1.2} do not require any assumption concerning the sign of $u_0$.
\vspace{3pt}
\newline
{\rm(ii)} It follows from Theorems {\rm\ref{Theorem:1.1}} and {\rm\ref{Theorem:1.2}} that, for forcing terms $h\in C_0^\alpha\cap L^1$ with $\int h>0$, the critical exponent for \eqref{eq:1.1} is given by
\begin{equation}
m^*(\theta):=
\left\{
\begin{array}{lll}
{\displaystyle\frac{Q-2\theta}{Q-2-2\theta}} 
&\mbox{if}
& -1<\theta<0,\vspace{5pt}\\
\infty &\mbox{if}& \theta>0.
\end{array}
\right.
\end{equation}
Observe also that, since $Q=K+2n\geq 3$,
\[
\lim_{\theta\to 0^-}m^*(\theta)
=
\frac{Q}{Q-2},
\qquad
\lim_{\theta\to 0^+}m^*(\theta)
=
\infty.
\]
Thus,
\[
\lim_{\theta\to 0^-}m^*(\theta)
\neq
\lim_{\theta\to 0^+}m^*(\theta),
\]
which shows that the critical exponent $m^*(\theta)$ is discontinuous
at $\theta=0$.
\end{remark}

The remainder of this paper is structured as follows.

Section~\ref{section:1} reviews fundamental definitions and key properties of the Grushin operator, along with relevant heat semigroup estimates. Section~\ref{section:2} addresses the local existence of solutions to equation~\eqref{eq:1.1}. Subsequently, Section~\ref{section:3} is devoted to establishing the proofs of Theorems~\ref{Theorem:1.1} and~\ref{Theorem:zeromass}, while the global existence result formulated in Theorem~\ref{Theorem:1.2} is proved in the final section.

\section{Preliminaries}\label{section:1}

In this section, we recall some basic facts concerning the Grushin operator that will be used throughout the paper. We first introduce the natural anisotropic dilations and the associated homogeneous dimension. We then define the Grushin gauge and the function spaces used in the sequel. The Grushin gauge and its basic properties are recalled from \cite{Liu}, while the associated heat semigroup and its $L^q-L^r$ estimates are based on the results established in \cite{OV25, OV26, GGS}.

Let
$x\in\mathbb{R}^K, y\in\mathbb{R}^n,$
and consider the Grushin operator
\[
    \Delta_{\mathcal G}
    =
    \frac{1}{2}\left(\Delta_x+|x|^2\Delta_y\right).
\]
The natural anisotropic dilation associated with
$\Delta_{\mathcal G}$ is given by
\begin{equation}\label{eq:grushin_dilation}
    \delta_\lambda(x,y)
    =
    (\lambda x,\lambda^2y),
    \qquad \lambda>0.
\end{equation}
Thus, the $x$-variables have weight one, whereas the $y$-variables
have weight two. Under this dilation, the Lebesgue measure transforms
as follows: if $(x,y)=\delta_\lambda(x',y')$, then
$dx\,dy
    =
    \lambda^{K+2n}\,dx'\,dy',$
which leads to the homogeneous dimension $Q=K+2n.$
Notice that $Q$ is strictly larger than the (Euclidean) topological dimension
$K+n$.

Moreover, the dilation is compatible with the Grushin operator. If
\[
    f_\lambda(x,y)
    =
    f(\lambda x,\lambda^2y),
\]
then
\begin{equation}\label{eq:operator_scaling}
    \Delta_{\mathcal G}f_\lambda(x,y)
    =
    \lambda^2
    (\Delta_{\mathcal G}f)(\lambda x,\lambda^2y).
\end{equation}
Hence, $\Delta_{\mathcal G}$ is homogeneous of degree two with
respect to the anisotropic dilation \eqref{eq:grushin_dilation}.
The homogeneous dimension $Q$ will play a fundamental role in the
heat-semigroup estimates and in the critical behavior studied below.

\begin{definition}[Grushin gauge]\label{def:gauge}
The Grushin gauge associated with the Grushin operator
$\Delta_{\mathcal{G}}$ and the natural dilation
$\delta_{\lambda}(x,y)=(\lambda x,\lambda^{2}y)$ is defined by
\begin{equation}\label{eq:gauge}
\rho(x,y) := \Bigl(|x|^{4}+4|y|^{2}\Bigr)^{1/4},
\qquad (x,y)\in\mathbb{R}^{K}\times\mathbb{R}^{n}.
\end{equation}
\end{definition}
This function plays the role of the Euclidean norm in the underlying Grushin geometry and satisfies the following properties.

The Grushin gauge \(\rho\) defined in \eqref{eq:gauge} has the following properties:
\begin{enumerate}
\item[\rm(i)]
\textbf{Homogeneity:}
\(\rho(\lambda x,\lambda^{2}y)=\lambda\,\rho(x,y)\)
for every \(\lambda>0\).
\item[\rm(ii)]
\textbf{Smoothness:}
\(\rho\in C^{\infty}(\mathbb{R}^{K+n}\setminus\{0\})\).
\item[\rm(iii)]
\textbf{Positivity:}
\(\rho(x,y)>0\) for every \((x,y)\neq(0,0)\).
\end{enumerate}

\begin{remark}
The factor $4=(\alpha+1)^2\big|_{\alpha=1}$ in \eqref{eq:gauge} is inherited from the general gauge norm introduced in \cite{Liu} for
$\mathcal{L}_{\alpha}=\Delta_{x}+|x|^{2\alpha}\Delta_{y}$ evaluated at
$\alpha=1$, which corresponds to our operator
$\Delta_{\mathcal{G}}=\tfrac{1}{2}(\Delta_{x}+|x|^{2}\Delta_{y})$.
\end{remark}


For \(1\leq r\leq\infty\), we denote by \(L^{r}(\mathbb{R}^{K+n})\) the standard Lebesgue space equipped with the norm \(\|\cdot\|_{L^{r}}\). We use \(C_{0}(\mathbb{R}^{K+n})\) to denote the Banach space of continuous functions \(f:\mathbb{R}^{K+n}\to\mathbb{R}\) that vanish at infinity, that is, $ \lim_{|(x,y)|\to\infty}f(x,y)=0,
$ endowed with the supremum norm \(\|f\|_{L^{\infty}}\). For \(\alpha\in(0,1)\), we define $
C_{0}^{\alpha}(\mathbb{R}^{K+n})
:=
C^{\alpha}(\mathbb{R}^{K+n})\cap C_{0}(\mathbb{R}^{K+n}),$ which consists of the \(\alpha\)-Hölder continuous functions vanishing at infinity. For a Banach space $X$ and $T>0$, we denote by $C([0,T],X)$ the collection of all continuous $X$-valued functions on the interval $[0,T]$, endowed with the norm

$$
\|u\|_{C([0,T],X)}
:=
\sup_{t\in[0,T]}\|u(t)\|_{X}.
$$

The heat equation associated with $\Delta_{\mathcal{G}}$,
\[
    \partial_{t}u \;=\; \Delta_{\mathcal{G}}u,
    \qquad u(0,x,y) \;=\; u_{0}(x,y),
\]
has a heat kernel $\mathcal{K}(x,x_{0},y;\,t)$ given explicitly in \cite{OV26,CCFI}:
\begin{equation}\label{eq:kernel}
    \mathcal{K}(x,x_{0},y;\,t)
    \;=\;
    \frac{1}{(2\pi)^{\frac{K+2n}{2}}}
    \int_{\mathbb{R}^{n}}
    \left(\frac{|\xi|}{\sinh(|\xi|t)}\right)^{\!\!K/2}
    e^{\,i\xi\cdot y
       \,-\,\frac{|\xi|}{2}
       \bigl((|x|^{2}+|x_{0}|^{2})\coth(|\xi|t)
       -2x\cdot x_{0}\,\mathrm{csch}(|\xi|t)\bigr)
    }\,d\xi,
\end{equation}
for $(x,x_{0},y)\in\mathbb{R}^{2K+n}$ and $t>0$.
Let $(\mathcal{G}_s(t))_{t\ge0}$ be the semigroup associated with the Grushin
operator $\Delta_\mathcal{G}$, defined by
\begin{equation}\label{eq:2.1}
\mathcal{G}_s(t)\vartheta(x,y)
=
\int_{\mathbb R^{K+n}}
\mathcal{K}(x,w,y-\mu;t)\vartheta(w,\mu)\,dw\,d\mu,
\end{equation}
where $\mathcal{K}$ denotes the Grushin heat kernel \eqref{eq:kernel}. In the following lemma, we write $\mathcal{K}_t(x,w,y) : = \mathcal{K}(x,w,y;t)$. Recall that $\mathcal{K}_t\ge0$ and $\int_{\mathbb{R}^{K+n}}\mathcal{K}_t(x,w,y-\mu)\,dw\,d\mu=1$ for all $(x,y)$ and $t>0$.

\begin{lemma}\label{approxid}
	\begin{enumerate}
\item If $\vartheta$ is uniformly continuous and bounded in $\R^{K+n}$, then $$\lim_{t\rightarrow0^+} \int_{\R^{K+n}}\vartheta(w,\mu)\, \mathcal{K}_t(x,w,y-\mu)  \di w\,\di\mu = \vartheta(x,y) ,$$
		uniformly in $(x,y)\in\R^{K+n}$.
        \item If $\vartheta \in L^p(\R^{K+n})$, $1 \leq p < \infty$, then
$$        
\lim_{t \to 0^+}\left\|\int_{\R^{K+n}} 
 \vartheta(w,\mu)\,\mathcal{K}_t(x,w,y - \mu)\, \di w\, \di \mu
- \vartheta(x,y)
\right\|_{L^p(\R^{K+n})} = 0.
$$
\item If $\vartheta\in L^\infty(\R^{K+n})$ is continuous, then 
		$$\lim_{t\rightarrow0^+} \int_{\R^{K+n}} \vartheta(w,\mu)\, \mathcal{K}_t(x,w,y-\mu)  \di w\,\di\mu = \vartheta(x,y) ,$$
		uniformly on compact sets.
	\end{enumerate}
\end{lemma}

The next result follows as an immediate consequence of Lemma \ref{approxid}.

\begin{lemma}\label{lem:2.1}
Let $\vartheta$ be a uniformly continuous and bounded function on
$\mathbb R^{K+n}$. Then,
\begin{equation}\label{eq:2.2}
\lim_{t\to0^+}
\mathcal{G}_s(t)\vartheta(x,y)
=
\vartheta(x,y),
\qquad
(x,y)\in\mathbb R^{K+n}.
\end{equation}
Moreover, if $\vartheta\in L^q(\mathbb R^{K+n})$,
$1\le q<\infty$, then
\[
\lim_{t\to0^+}
\|\mathcal{G}_s(t)\vartheta-\vartheta\|_{L^q(\mathbb R^{K+n})}
=
0.
\]
\end{lemma}

\begin{theorem}\label{thm:2.2}
Let $1\le q\le r\le\infty$. Then, for every
$\vartheta\in L^q(\mathbb R^{K+n})$,
\begin{equation}\label{eq:2.3}
\|\mathcal{G}_s(t)\vartheta\|_{L^r(\mathbb R^{K+n})}
\le
C_1t^{-\frac{Q}{2}
\left(\frac1q-\frac1r\right)}
\|\vartheta\|_{L^q(\mathbb R^{K+n})},
\qquad t>0.
\end{equation}
Furthermore, $(\mathcal{G}_s(t))_{t\ge0}$ is a strongly continuous semigroup on
$L^q(\mathbb R^{K+n})$ for every $1\le q<\infty$, and on $C_0(\mathbb R^{K+n})$.
\end{theorem}

Moreover, since $\mathcal{K}_t\ge0$, $\mathcal{K}_t$ is symmetric in $(x,y)$ and $(w,\mu)$, and has unit mass, Jensen's (or Young's) inequality yields the contractive estimate
\begin{equation}\label{eq:2.4}
\|\mathcal{G}_s(t)\vartheta\|_{L^q(\mathbb R^{K+n})}
\le
\|\vartheta\|_{L^q(\mathbb R^{K+n})},
\qquad
1\le q\le\infty,\quad t>0.
\end{equation}
(Note that \eqref{eq:2.4} does not follow from \eqref{eq:2.3} with $q=r$ unless $C_1\le1$.)

\section{Local existence: Proof of Theorem \ref{Proposition:2.1}}\label{section:2}

The purpose of this section is to prove the local existence of solutions for the Cauchy problem~\eqref{eq:1.1}.

\begin{proof}
We proceed first with the proof of part~(i), starting with uniqueness. Let
$T>0$ and suppose that
$u_1,u_2\in C([0,T],C_0(\mathbb{R}^{K+n}))$
are two solutions of \eqref{eq:1.2}. We first recall the elementary
inequality
\begin{equation}
\label{eq:2.5}
|a^m-b^m|
\le
m\max\{a^{m-1},b^{m-1}\}|a-b|,
\qquad a,b\ge0.
\end{equation}
Applying \eqref{eq:2.5} with $a=|u_1|$, $b=|u_2|$ and using $\big||u_1|-|u_2|\big|\le|u_1-u_2|$, it follows from \eqref{eq:2.4} that
\[
\|u_1(t)-u_2(t)\|_{L^\infty}
\le
C\int_0^t
\|u_1(\xi)-u_2(\xi)\|_{L^\infty}\,d \xi,
\qquad
0\le t\le T,
\]
where $C=m\max\{\|u_1\|_{L^\infty((0,T),L^\infty)},\|u_2\|_{L^\infty((0,T),L^\infty)}\}^{m-1}<\infty$.
An application of Gronwall's inequality immediately yields $$u_1(t,x,y)\equiv u_2(t,x,y)$$ for all $t \in [0,T]$ and $(x,y) \in \mathbb R^{K+n}$ which establishes the uniqueness of the solution.

Concerning the existence property, fix $T \in (0,1]$ (to be chosen below) and introduce the set 
\begin{equation}
\label{eq:2.6}
\mathcal{Y}=\left\{w\in C([0,T],C_0(\mathbb{R}^{K+n})):\, \|w\|_{L^\infty((0,T),L^\infty)}\leq 2\varepsilon_\infty(u_0,h)\right\},
\end{equation}
where
$\varepsilon_\infty(u_0,h)=\max\left\{\|u_0\|_{L^\infty},\|h\|_{L^\infty}\right\}$. We shall work on $ \mathcal{Y}$ endowed with the metric associated with
the norm of
$C([0,T],C_0(\mathbb{R}^{K+n}))$, given by,
\begin{equation}\label{eq:2.7}
\mathfrak{d}(w_1,w_2)=\|w_1-w_2\|_{L^\infty((0,T),L^\infty)},\quad w_1,w_2\in  \mathcal{Y}.
\end{equation}
Given $w\in  \mathcal{Y}$, let 
\begin{equation}
\label{eq:2.8}
(\Phi w)(t):=\mathcal{G}_s(t) u_0+\int_0^t \mathcal{G}_s(t- \xi) |w(\xi)|^m d\xi+ \int_0^t \xi^\theta\mathcal{G}_s(t- \xi)h\,d \xi,\quad 0\leq t\leq T.
\end{equation}
Using the facts that
$u_0,h\in C_0(\mathbb R^{K+n})$,
$\theta>-1$, and
$w\in \mathcal{Y}$, we deduce that
\[
\Phi: \mathcal{Y}\longrightarrow
C([0,T],C_0(\mathbb R^{K+n})).
\]
In particular,
\[
\Phi w\in C([0,T],C_0(\mathbb R^{K+n})).
\]
Using \eqref{eq:2.4}, we obtain
\begin{align*}
\|(\Phi w)(t)\|_{L^\infty} 
&
\le \|\mathcal{G}_s(t) u_0\|_{L^\infty}
+\int_0^t \left\|\mathcal{G}_s(t- \xi)|w(\xi)|^m\right\|_{L^\infty} \,d \xi
+\int_0^t \xi^\theta \left \|\mathcal{G}_s(t- \xi) h\right \|_{L^\infty}\,d \xi
\\
&
\le \|u_0\|_{L^\infty} + \int_0^t \|w(\xi)\|^m_{L^\infty}d \xi +\|h\|_{L^{\infty}}\int_0^t \xi^\theta d \xi\\
&
\le \|u_0\|_{L^\infty}
+T \|w\|_{L^\infty((0,T),L^\infty)}^m
+\frac{T^{\theta+1}}{\theta+1}\|h\|_{L^\infty}
\\
&
\le 
\left(1+\frac{T^{\theta+1}}{\theta+1}\right)\varepsilon_\infty(u_0,h)
+2^m\varepsilon_\infty(u_0,h)^mT
\end{align*}
for all $t\in (0,T]$. Thus,
\begin{equation}
\label{eq:2.9}
\|\Phi w\|_{L^\infty((0,T),L^\infty)}
\le \left(1+\frac{T^{\theta+1}}{\theta+1}+2^m\varepsilon_\infty(u_0,h)^{m-1}T\right)\varepsilon_\infty(u_0,h).
\end{equation}
Taking $T>0$ sufficiently small, we have
\begin{equation}
\label{eq:2.10}
\frac{T^{\theta+1}}{\theta+1}+2^m\varepsilon_\infty(u_0,h)^{m-1}T\le 1
\qquad\text{and}\qquad
m\,2^{m-1}\varepsilon_\infty(u_0,h)^{m-1}T\le \frac12 .
\end{equation}
Then, by \eqref{eq:2.9}, one obtains
$$
\|\Phi w\|_{L^\infty((0,T),L^\infty)}\le 2 \varepsilon_\infty(u_0,h),
$$
Consequently, we have $\Phi( \mathcal{Y})\subset \mathcal{Y}.$
Moreover, for any $w_1,w_2\in \mathcal{Y}$, combining
\eqref{eq:2.4}, \eqref{eq:2.5}, and \eqref{eq:2.8}, we obtain
\begin{equation}
\label{eq:2.11}
\begin{split}
\|(\Phi w_1)(t)-(\Phi w_2)(t)\|_{L^\infty}
&
\le \int_0^t \left\|\mathcal{G}_s(t- \xi) \left(|w_1(\xi)|^m-|w_2(\xi)|^m\right)\right\|_{L^\infty}\,d \xi
\\
&
\le \int_0^t \| |w_1(\xi)|^m-|w_2(\xi)|^m\|_{L^\infty}\,d \xi
\\
&
\le m \left(2\varepsilon_\infty(u_0,h)\right)^{m-1}T\|w_1-w_2\|_{L^\infty((0,T),L^\infty)}
\end{split}
\end{equation}
for all $t\in (0,T]$, where we used \eqref{eq:2.5} together with $\|w_i\|_{L^\infty((0,T),L^\infty)}\le 2\varepsilon_\infty(u_0,h)$. By the second condition in \eqref{eq:2.10} and \eqref{eq:2.11}, one obtains
$$
\|\Phi w_1-\Phi w_2\|_{L^\infty((0,T),L^\infty)}\leq \frac{1}{2}\, \mathfrak{d}(w_1,w_2),
$$
so that $\Phi$ defines a contraction on $ \mathcal{Y}$. Since
$( \mathcal{Y},\mathfrak{d})$ is complete, the Banach fixed-point theorem guarantees
the existence of a unique fixed point $u\in \mathcal{Y}$. By the
definition of $\Phi$, this fixed point satisfies \eqref{eq:1.2}. Moreover,
it is the unique mild solution of \eqref{eq:1.2} belonging to
$C([0,T],C_0(\mathbb{R}^{K+n}))$ and assertion~(i) follows.


\vspace{3pt}

We next establish the assertion~(ii).
The solution $u$ obtained above can be continued beyond its initial interval of existence, owing to the uniqueness established previously. Hence, there exists a maximal interval $[0,T_{\mathrm{ext}})$ on which the solution is defined, where
$$
T_{\mathrm{ext}}
=
\sup\left\{
t>0:\,\exists\,u\in C([0,t],C_0(\mathbb{R}^{K+n}))
\text{ satisfying \eqref{eq:1.2}}
\right\}.
$$
Assume, by contradiction, that $T_{\mathrm{ext}}<\infty$ and that $\|u(t)\|_{L^\infty}\not\to\infty$ as $t\to T_{\mathrm{ext}}^-$. Then there exist $R>0$ and a sequence $t_j\to T_{\mathrm{ext}}^-$ such that
\begin{equation}
\label{eq:2.12}
\|u(t_j)\|_{L^\infty}\le R,\quad  j\in\mathbb N.
\end{equation}
Let $\tau\in\left(T_{\mathrm{ext}}/2,T_{\mathrm{ext}}\right)$ be any time with $\|u(\tau)\|_{L^\infty}\le R$. For $0<\kappa<T_{\mathrm{ext}}$, let us define the set
$$
\mathcal{Z}=\left\{v\in C([0,\kappa],C_0(\mathbb{R}^{K+n})):\, \|v\|_{L^\infty((0,\kappa),L^\infty)}\le 2 \varepsilon_\infty(R,h)\right\},
$$
where $\varepsilon_\infty(R,h)=\max\left\{R,\|h\|_{L^\infty}\right\}$.
For $v\in \mathcal{Z}$, define
$$
(\Psi v)(t):=\mathcal{G}_s(t)u(\tau)+\int_0^t \mathcal{G}_s(t- \xi)|v(\xi)|^m\,d \xi+\int_0^t (\xi+\tau)^\theta \mathcal{G}_s(t- \xi) h \,d \xi,\quad 0\le t\le \kappa.
$$
As in the case of $ \mathcal{Y}$ and $\Phi w$, we equip $ \mathcal{Z}$ with the metric $\mathfrak{d}$ given by \eqref{eq:2.7}. Moreover, we have
$\Psi v\in C([0,\kappa],C_0(\mathbb{R}^{K+n}))$.
It then follows from \eqref{eq:2.4} and $\|u(\tau)\|_{L^\infty}\le R$ that
\begin{equation}
\label{eq:2.13}
\begin{split}
\|(\Psi v)(t)\|_{L^\infty} 
&
\le \|\mathcal{G}_s(t) u(\tau)\|_{L^\infty}
+\int_0^t \left\|\mathcal{G}_s(t- \xi) |v(\xi)|^m\right\|_{L^\infty} \,d \xi
\\
& 
+\int_0^t (\xi+\tau)^\theta \left \|\mathcal{G}_s(t- \xi) h\right \|_{L^\infty}\,d \xi
\\
&
\le  
\|u(\tau)\|_{L^\infty}+\kappa \|v\|_{L^\infty((0,\kappa),L^\infty)}^m+\frac{(t+\tau)^{\theta+1}-\tau^{\theta+1}}{\theta+1}\|h\|_{L^\infty}
\\
&
\le  
\varepsilon_\infty(R,h)+2^m\varepsilon_\infty(R,h)^m\kappa+\frac{(t+\tau)^{\theta+1}-\tau^{\theta+1}}{\theta+1}\varepsilon_\infty(R,h)
\end{split}
\end{equation}
for all $t \in [0,\kappa]$. The mean value theorem can now be applied to show that, for every $t\in(0,\kappa]$, there is a point $c_{t,\tau}\in(\tau,t+\tau)$ such that
\begin{equation}
\label{eq:2.14}
\frac{(t+\tau)^{\theta+1}-\tau^{\theta+1}}{\theta+1} =c_{t,\tau}^\theta t\le c_{t,\tau}^\theta \kappa.
\end{equation}
By the definition of $\tau$ it follows that
$$
\frac{T_{\mathrm{ext}}}{2}<\tau<c_{t,\tau}<t+\tau<2T_{\mathrm{ext}},
$$
using \eqref{eq:2.14}, we have
$$
C_\theta \kappa \ge \frac{(t+\tau)^{\theta+1}-\tau^{\theta+1}}{\theta+1}
$$
for all $t\in (0,\kappa]$, where $C_\theta=T_{\mathrm{ext}}^\theta\max\{2^\theta,2^{-\theta}\}$.
Combining the above estimate with \eqref{eq:2.13}, we arrive at
\begin{equation}
\label{eq:2.15}
\|\Psi v\|_{L^\infty((0,\kappa),L^\infty)}
\le \left(1+2^m\varepsilon_\infty(R,h)^{m-1}\kappa+C_\theta \kappa\right)\varepsilon_\infty(R,h).
\end{equation}
Choose $\kappa\in(0,T_{\mathrm{ext}})$ in such a way that
\begin{equation}
\label{eq:2.16}
2^m\varepsilon_\infty(R,h)^{m-1}\kappa+C_\theta \kappa\le1
\qquad\text{and}\qquad
m\,2^{m-1}\varepsilon_\infty(R,h)^{m-1}\kappa\le\frac12 .
\end{equation}
We stress that $\kappa$ depends only on $R$, $m$, $\theta$, $\|h\|_{L^\infty}$ and $T_{\mathrm{ext}}$, and not on the particular choice of $\tau\in(T_{\mathrm{ext}}/2,T_{\mathrm{ext}})$ with $\|u(\tau)\|_{L^\infty}\le R$.
Then, by \eqref{eq:2.15}, we get
$$
\|\Psi v\|_{L^\infty((0,\kappa),L^\infty)}\le 2\varepsilon_\infty(R,h),
$$
which shows that $\Psi(\mathcal{Z})\subset\mathcal{Z}$. Next, we verify the contractivity of $\Psi$. In view of the second condition in \eqref{eq:2.16}, an estimate analogous to \eqref{eq:2.11} yields $\mathfrak{d}(\Psi v_1,\Psi v_2)\le\frac12\mathfrak{d}(v_1,v_2)$, so $\Psi:  \mathcal{Z}\to  \mathcal{Z}$ is a contraction. 

Now, using \eqref{eq:2.12}, we fix $\tau=t_j$ for some $j$ with $\max\{T_{\mathrm{ext}}/2,T_{\mathrm{ext}}-\kappa\}<t_j<T_{\mathrm{ext}}$. An application of the Banach fixed-point theorem gives a unique function $v\in \mathcal{Z}$ such that
$$
v(t)=\mathcal{G}_s(t)u(\tau)+\int_0^t \mathcal{G}_s(t- \xi)|v(\xi)|^m\,d \xi+\int_0^t (\xi+\tau)^\theta \mathcal{G}_s(t- \xi) h \,d \xi,\quad 0\le t\le \kappa.
$$
Let
$$
\widetilde{u}(t)
=\left\{
\begin{array}{lll}
u(t) &\mbox{if}& \tau \ge t\ge 0,\vspace{5pt}\\
v(t- \tau) &\mbox{if}& \tau +\kappa\ge t\ge \tau.
\end{array}
\right.
$$
Since $u(\tau)=\mathcal{G}_s(\tau)u_0+\int_0^\tau\mathcal{G}_s(\tau-\xi)\left(|u(\xi)|^m+\xi^\theta h\right)d\xi$, the semigroup property $\mathcal{G}_s(t)\\\mathcal{G}_s(\tau)=\mathcal{G}_s(t+\tau)$ shows that $\widetilde{u}\in C([0,\tau+\kappa],C_0(\mathbb{R}^{K+n}))$ solves \eqref{eq:1.2} on $[0,\tau+\kappa]$, where $T_{\mathrm{ext}}<\tau+\kappa$. This contradicts the maximality of $T_{\mathrm{ext}}$. Thus, whenever $T_{\mathrm{ext}}<\infty$, we have $\lim_{t\to T_{\mathrm{ext}}^-}\|u(t)\|_{L^\infty}= \infty$. Hence, the claim in~(ii) is established.
\vspace{3pt}

We proceed next with the proof of assertion~(iii). Rather than working with the functional space $ \mathcal{Y}$ introduced in \eqref{eq:2.6}, we consider the set
\begin{align*}
&
 \mathcal{Y}_r=\left\{w\in C([0,T],C_0(\mathbb{R}^{K+n}))\cap C([0,T],L^r):\right.
\\
&
\hspace{3cm}
\left.
\|w\|_{L^\infty((0,T),L^r)}\le 2 \varepsilon_r(u_0,h), \quad \|w\|_{L^\infty((0,T),L^\infty)}\le 2 \varepsilon_\infty(u_0,h) 
\right\},
\end{align*}
where $\varepsilon_r(u_0,h)=\max\left\{\|u_0\|_{L^r},\|h\|_{L^r}\right\}$.
The set $ \mathcal{Y}_r$ is equipped with the metric
$$
\mathfrak{d}_r(w_1,w_2)=\|w_1-w_2\|_{L^\infty((0,T),L^r)}+\|w_1-w_2\|_{L^\infty((0,T),L^\infty)},
\qquad w_1,w_2\in  \mathcal{Y}_r.
$$
Using the fact that
$$\||w(t)|^m\|_{L^r}\le\|w(t)\|^{m-1}_{L^\infty}\|w(t)\|_{L^r}$$ and $$\big\||w_1|^m-|w_2|^m\big\|_{L^r}\le m\max\{\|w_1\|_{L^\infty},\|w_2\|_{L^\infty}\}^{m-1}\|w_1-w_2\|_{L^r}$$ an application of the argument developed in the proof of assertion~(i) gives a unique solution $u\in \mathcal{Y}_r$ on a short interval $[0,T]$. To see that the $L^r$-regularity persists on the whole interval $[0,T_{\mathrm{ext}})$, fix $T'<T_{\mathrm{ext}}$ and set $M'=\sup_{0\le t\le T'}\|u(t)\|_{L^\infty}<\infty$. By \eqref{eq:1.2} and \eqref{eq:2.4},
$$
\|u(t)\|_{L^r}\le \|u_0\|_{L^r}+\frac{(T')^{\theta+1}}{\theta+1}\|h\|_{L^r}+(M')^{m-1}\int_0^t\|u(\xi)\|_{L^r}\,d\xi,\qquad 0\le t\le T',
$$
so Gronwall's inequality shows that $\|u(t)\|_{L^r}$ stays bounded on $[0,T']$; repeating the local argument from any time in $[0,T')$ (with a step size depending only on these bounds) yields $u\in C([0,T'],L^r)$. Since $T'<T_{\mathrm{ext}}$ is arbitrary, $u\in C([0,T_{\mathrm{ext}}),C_0(\mathbb{R}^{K+n}))\cap C([0,T_{\mathrm{ext}}),L^r)$.
Therefore, assertion~(iii) is established.
\end{proof}
\section{Blow-up of solutions: Proof of Theorem \ref{Theorem:1.1}}\label{section:3}

We first show that mild solutions satisfy the weak formulation of \eqref{eq:1.1}; this allows us to apply the test-function method without using any additional regularity of $u$. We shall use two standard properties of the Grushin heat semigroup, which follow from the explicit kernel \eqref{eq:kernel} (see \cite{OV26,CCFI}):
\begin{itemize}
\item[(S1)] \emph{Symmetry:} $\mathcal{K}(x,w,y-\mu;t)=\mathcal{K}(w,x,\mu-y;t)$, so that $$\int(\mathcal{G}_s(t)f)\,g\,dz=\int f\,(\mathcal{G}_s(t)g)\,dz$$ for $f\in L^\infty$, $g\in L^1$ and $t>0$;
\item[(S2)] \emph{Generator on test functions:} for $\varphi\in C^2_c(\mathbb{R}^{K+n})$ one has $$\mathcal{G}_s(r)\varphi-\varphi=\int_0^r\mathcal{G}_s(\sigma)\Delta_{\mathcal G}\varphi\,d\sigma$$ in $L^1(\mathbb{R}^{K+n})$, $r>0$. (For $\varphi\in C_c^\infty$ this follows from $\partial_t\mathcal{K}=\Delta_{\mathcal G}\mathcal{K}$ and (S1); the case $\varphi\in C^2_c$ follows by mollification.) Consequently, by the strong continuity of $\mathcal{G}_s$ on $L^1$, $r^{-1}\big(\mathcal{G}_s(r)\varphi-\varphi\big)\to\Delta_{\mathcal G}\varphi$ in $L^1$ as $r\to0^+$.
\end{itemize}

In the following result, we show that the mild solutions are weak solutions
\begin{lemma}\label{lem:weak}
Let $0<T_*\le\infty$ and let $u\in C([0,T_*),C_0(\mathbb{R}^{K+n}))$ satisfy \eqref{eq:1.2} for $0\le t<T_*$. Let $\psi:(0,T_*)\times\mathbb{R}^{K+n}\to\mathbb{R}$ have compact support in $(0,T_*)\times\mathbb{R}^{K+n}$, and assume that $\psi$ is $C^1$ in $t$ and $C^2$ in $z$, with $\psi,\partial_t\psi,\Delta_{\mathcal G}\psi$ continuous. Then
\begin{equation}\label{eq:weak}
-\int_0^{T_*}\!\!\int_{\mathbb{R}^{K+n}} u\left(\partial_t\psi+\Delta_{\mathcal G}\psi\right)dz\,dt
=\int_0^{T_*}\!\!\int_{\mathbb{R}^{K+n}}\left(|u|^m+t^\theta h\right)\psi\,dz\,dt .
\end{equation}
\end{lemma}

\begin{proof}
Set $F(t)=|u(t)|^m+t^\theta h$; then $F\in C((0,T_*),C_0(\mathbb{R}^{K+n}))$. For $0<t<t+r<T_*$, the semigroup property and \eqref{eq:1.2} give
$$
u(t+r)=\mathcal{G}_s(r)u(t)+\int_t^{t+r}\mathcal{G}_s(t+r-\sigma)F(\sigma)\,d\sigma .
$$
Let $g(t)=\int u(t)\psi(t)\,dz$. Pairing the above identity with $\psi(t)$ and using (S1), we obtain
\begin{align*}
\frac{g(t+r)-g(t)}{r}
&=\int u(t)\,\frac{\mathcal{G}_s(r)\psi(t)-\psi(t)}{r}\,dz
+\frac1r\int_t^{t+r}\!\!\int F(\sigma)\,\mathcal{G}_s(t+r-\sigma)\psi(t)\,dz\,d\sigma\\
&\quad+\int u(t+r)\,\frac{\psi(t+r)-\psi(t)}{r}\,dz .
\end{align*}
As $r\to0^+$, the first term tends to $\int u(t)\Delta_{\mathcal G}\psi(t)\,dz$ by (S2), since $u(t)$ is bounded; the second tends to $\int F(t)\psi(t)\,dz$, by the continuity of $F$ with values in $C_0$ and the strong continuity of $\mathcal{G}_s$ on $L^1$; and the third tends to $\int u(t)\partial_t\psi(t)\,dz$, by the continuity of $u$ with values in $L^\infty$ and the uniform convergence of the difference quotients of $\psi$ on its compact support. Hence $g$ is continuous and has a continuous right derivative
$$
g'(t)=\int\Big(u\,\partial_t\psi+u\,\Delta_{\mathcal G}\psi+F\psi\Big)(t)\,dz
$$
on $(0,T_*)$; therefore $g\in C^1((0,T_*))$. Since $g$ has compact support in $(0,T_*)$, $\int_0^{T_*}g'(t)\,dt\\=0$, which is \eqref{eq:weak}.
\end{proof}

\begin{proof}[Proof of Theorem \ref{Theorem:1.1}~(i)]

Suppose for contradiction that $T_{\mathrm{ext}}=\infty$, i.e. $$u\in C([0,\infty),C_0(\mathbb{R}^{K+n}))$$ solves \eqref{eq:1.2} globally. For notational convenience, we write
$z=(x,y)$ and $z'=(x',y')$ in $\mathbb{R}^{K+n}$, with
$dz=dx\,dy$ and $dz'=dx'\,dy'$. We choose $\omega,\zeta\in C^\infty([0,\infty))$ satisfying 
\begin{equation}\label{etafunction}
\zeta\geq 0,\,\,\, \zeta\not\equiv 0,\,\,\, \mbox{supp}(\zeta)\subset (0,1).
\end{equation}
and
\begin{equation}
\label{eq:3.1}
0\le \omega\le 1;\,\,\, \omega\equiv 1 \mbox{ in } [0,1];\,\,\, \omega\equiv 0 \mbox{ in } [2,\infty)
\end{equation}
Let $T > 0$ be sufficiently large, we introduced the test function
$$
\vartheta_T(t,z)=\zeta_T(t) \eta_T(z),\quad (t,z)\in [0,T]\times \mathbb{R}^{K+n},
$$
where
\begin{equation}\label{eq:3.2}
\zeta_T(t)=\zeta\left(\frac{t}{T}\right)^{\frac{m}{m-1}},\quad  \eta_T(z)=\omega\left(\frac{\rho(z)^2}{T}\right)^{\frac{2m}{m-1}}.
\end{equation}
where $\rho(z) = \rho(x,y)$ is the Grushin gauge given by \eqref{eq:gauge}.

By \eqref{eq:3.1} and \eqref{eq:3.2}, it follows that
\begin{equation}\label{eq:3.3}
|\Delta_\mathcal{G} \eta_T(z)|\le \frac{C}{T}\omega\left(\frac{\rho(z)^2}{T}\right)^{\frac{2}{m-1}},\qquad z\in\mathbb R^{K+n}.
\end{equation}
Indeed, write $\ell=\frac{2m}{m-1}$, $s=\rho^2/T$ and $\Gamma(f)=\frac12\left(|\nabla_xf|^2+|x|^2|\nabla_yf|^2\right)$. Then
$\Delta_{\mathcal G}(\omega(s)^\ell)\\=\ell\omega^{\ell-1}\omega'(s)\Delta_{\mathcal G}s+\left(\ell(\ell-1)\omega^{\ell-2}\omega'(s)^2+\ell\omega^{\ell-1}\omega''(s)\right)\Gamma(s)$, and this vanishes unless $1\le s\le 2$. Since $\rho^2$ is smooth away from the origin, $\Delta_{\mathcal G}\rho^2$ is $\delta_\lambda$-homogeneous of degree $0$ and $\Gamma(\rho^2)$ is homogeneous of degree $2$; hence both are bounded on $\{1\le\rho^2/T\le2\}$ by $C$ and $CT$ respectively. Therefore $|\Delta_{\mathcal G}s|+\Gamma(s)\le C/T$ there, and \eqref{eq:3.3} follows because $\ell-2=\frac{2}{m-1}$ and $0\le\omega\le1$.
Note that $\vartheta_T$ has compact support in $(0,T)\times\mathbb R^{K+n}$, since $\supp\zeta$ is a compact subset of $(0,1)$ and $\eta_T$ vanishes for $\rho(z)^2\ge 2T$. Moreover, since $\frac{m}{m-1}>1$ and $\frac{2m}{m-1}>2$, $\zeta_T$ is $C^1$ and $\eta_T$ is $C^2$ (recall that $\eta_T\equiv1$ near the origin, where $\rho$ is not smooth). Hence $\vartheta_T$ is an admissible test function in Lemma~\ref{lem:weak} (with $T_*=\infty$), which yields
\begin{equation}\label{eq;2.5}
\begin{aligned}
&
-\int_0^T\int_{\mathbb{R}^{K+n}} u\Delta_\mathcal{G} \vartheta_T\,dz\,dt
-\int_0^T\int_{\mathbb{R}^{K+n}} u\partial_t\vartheta_T\,dz\,dt\\
&
= \int_0^T\int_{\mathbb{R}^{K+n}} |u|^m\vartheta_T \,dz\,dt
+\int_0^T\int_{\mathbb{R}^{K+n}} t^\theta h \vartheta_T\,dz\,dt .
\end{aligned}
\end{equation}
(No contribution from $u_0$ appears, since $\vartheta_T$ vanishes near $t=0$; this is why no sign condition on $u_0$ is needed.) All integrals in \eqref{eq;2.5} are finite, since $u$ is bounded on the support of $\vartheta_T$.
Taking absolute values on the left hand side of \eqref{eq;2.5}, we get
\begin{equation}\label{eq:3.4}
\begin{split}
&
\int_0^T\int_{\mathbb{R}^{K+n}} |u|^m\vartheta_T \,dz\,dt
+\int_0^T\int_{\mathbb{R}^{K+n}} t^\theta h \vartheta_T\,dz\,dt 
\\
&
\le \int_0^T\int_{\mathbb{R}^{K+n}} |u| |\partial_t\vartheta_T|\,dz\,dt +\int_0^T\int_{\mathbb{R}^{K+n}} |u| |\Delta_\mathcal{G} \vartheta_T|\,dz\,dt.
\end{split}
\end{equation}
Writing $|u||\Delta_\mathcal{G}\vartheta_T|=\left(|u|\vartheta_T^{1/m}\right)\left(\vartheta_T^{-1/m}|\Delta_\mathcal{G}\vartheta_T|\right)$ (and similarly for $\partial_t\vartheta_T$) and applying the $\varepsilon$-Young inequality to the right-hand side of \eqref{eq:3.4}, we get
\begin{equation}
\label{eq:3.9}
\int_0^T\int_{\mathbb{R}^{K+n}} |u| |\Delta_\mathcal{G} \vartheta_T|\,dz\,dt
\le \frac{1}{2} \int_0^T\int_{\mathbb{R}^{K+n}} |u|^m\vartheta_T \,dz\,dt+C A_1(T)
\end{equation}
and
\begin{equation}
\label{eq:3.8}
\int_0^T\int_{\mathbb{R}^{K+n}} |u| |\partial_t \vartheta_T|\,dz\,dt
\le \frac{1}{2} \int_0^T\int_{\mathbb{R}^{K+n}} |u|^m\vartheta_T \,dz\,dt+CA_2(T), 
\end{equation}
where
$$
A_1(T):=\int_0^T\int_{\mathbb{R}^{K+n}} \vartheta_T^{\frac{-1}{m-1}}|\Delta_\mathcal{G} \vartheta_T|^{\frac{m}{m-1}} \,dz\,dt, 
\quad
A_2(T):=\int_0^T\int_{\mathbb{R}^{K+n}} \vartheta_T^{\frac{-1}{m-1}}|\partial_t\vartheta_T|^{\frac{m}{m-1}} \,dz\,dt.
$$
We now estimate $A_1(T).$

Since $\vartheta_T(t,z)=\zeta_T(t)\eta_T(z)$ and $\Delta_\mathcal{G}$ acts only in $z$, we have $\Delta_\mathcal{G} \vartheta_T = \zeta_T\Delta_\mathcal{G}\eta_T$. Computing the exponents:
\begin{equation}\label{eq:phi_estimate}
\begin{aligned}
\vartheta_T^{-\frac{1}{m-1}}
\left|\Delta_{\mathcal G}\vartheta_T\right|^{\frac{m}{m-1}}
&=
(\zeta_T\eta_T)^{-\frac{1}{m-1}}
\cdot
\zeta_T^{\frac{m}{m-1}}
\left|\Delta_{\mathcal G}\eta_T\right|^{\frac{m}{m-1}}\\
&=
\zeta_T^{\frac{m}{m-1}-\frac{1}{m-1}}
\cdot
\eta_T^{-\frac{1}{m-1}}
\left|\Delta_{\mathcal G}\eta_T\right|^{\frac{m}{m-1}}\\
&=
\zeta_T\,
\eta_T^{-\frac{1}{m-1}}
\left|\Delta_{\mathcal G}\eta_T\right|^{\frac{m}{m-1}}.
\end{aligned}
\end{equation}
Hence, $A_1(T)$ separates as
\begin{equation*}
\begin{split}
&
A_1(T)= \left(\int_0^T \zeta_T(t)\,dt\right) \left(\int_{\mathbb{R}^{K+n}} \eta_T^{\frac{-1}{m-1}} |\Delta_\mathcal{G} \eta_T|^{\frac{m}{m-1}}\,dz\right)= CT\cdot Q_1\\
\end{split}
\end{equation*}
We first observe that
\[
\int_0^T \zeta_T(t)\,dt
 = T\int_0^1 \zeta(\xi)^{\frac{m}{m-1}}\,d \xi
 = CT,
\]
where \(C=\int_0^1 \zeta(\xi)^{\frac{m}{m-1}}\,d \xi\).

Next, to estimate the spatial integral \(Q_1\), we perform the anisotropic scaling
$x=T^{1/2}x', y=Ty'.$
Under this change of variables, the Lebesgue measure transforms according to
\begin{equation}\label{eq:3.10}
\begin{aligned}
dx\,dy
= T^{\frac{K}{2}}T^{n}\,dx'dy'
= T^{\frac{Q}{2}}\,dz',
\end{aligned}
\end{equation}
while the homogeneous norm satisfies
\[
\frac{\rho(z)^2}{T}
=\rho(z')^2.
\]
Hence,
\begin{equation}\label{eq:3.11}
\begin{aligned}
\eta_T(z)
=\omega\!\left(\frac{\rho(z)^2}{T}\right)^{\frac{2m}{m-1}}
=\omega\!\left(\rho(z')^2\right)^{\frac{2m}{m-1}}
=:f_0(z'),
\end{aligned}
\end{equation}
which is independent of \(T\).

Furthermore, since
\[
\partial_{x_i}=T^{-1/2}\partial_{x_i'},\qquad
\partial_{y_j}=T^{-1}\partial_{y_j'},
\qquad\text{and}\qquad
|x|^2=T|x'|^2,
\]
we obtain
\[
(\Delta_G\eta_T)(T^{1/2}x',Ty')
=\frac12\left(
T^{-1}\Delta_{x'}
+T|x'|^2\,T^{-2}\Delta_{y'}
\right)f_0(z')
=\frac1T(\Delta_Gf_0)(z').
\]
Therefore,
\[
Q_1
=
T^{\frac{Q}{2}}
\cdot
T^{-\frac{m}{m-1}}
\int_{\mathbb{R}^{K+n}}
f_0^{-\frac{1}{m-1}}
\left|\Delta_G f_0\right|^{\frac{m}{m-1}}
\,dz'.
\]
Setting
\[
C_1:=
\int_{\mathbb{R}^{K+n}}
f_0^{-\frac{1}{m-1}}
\left|\Delta_G f_0\right|^{\frac{m}{m-1}}
\,dz',
\]
we obtain
\begin{equation}\label{eq:Q1}
Q_1
=
C_1
T^{\frac{Q}{2}-\frac{m}{m-1}}.
\end{equation}

The constant \(C_1\) is finite since the integrand is supported in the annulus
\[
\left\{z'\in\mathbb{R}^{K+n}:1\le \rho(z')^2\le2\right\},
\]
on which, by \eqref{eq:3.3} (with $T=1$),
\[
f_0^{-\frac{1}{m-1}}
\left|\Delta_G f_0\right|^{\frac{m}{m-1}}
\le C\,\omega^{-\frac{2m}{(m-1)^2}}\,\omega^{\frac{2m}{(m-1)^2}}=C
\]
is bounded and therefore integrable (the integrand is understood to be $0$ where $f_0=0$). Consequently,
\begin{equation}\label{eq:3.12bis}
A_1(T)\leq C T^{1+\frac{Q}{2}-\frac{m}{m-1}}.
\end{equation}
Similarly, $A_2$ separates as
\begin{equation}\label{eq:3.12}
A_2(T)
= \left(\int_0^T \zeta_T(t)^{\frac{-1}{m-1}} |\partial_t\zeta_T(t)|^{\frac{m}{m-1}}\,dt\right) \left(\int_{\mathbb{R}^{K+n}} \eta_T\,dz\right).
\end{equation}

Now, by the same Grushin scaling and using \eqref{eq:3.10} and \eqref{eq:3.11} we have
\begin{equation}\label{eq:intmu}
\int_{\mathbb{R}^{K+n}} \eta_T\,dz=T^{\frac{Q}{2}} \int_{\mathbb{R}^{K+n}} f_0(z')\,dz'=C T^{\frac{Q}{2}} 
\end{equation}
and
\begin{equation}\label{eq:inteta}
\int_0^T \zeta_T(t)^{\frac{-1}{m-1}} |\partial_t\zeta_T(t)|^{\frac{m}{m-1}}\,dt=C T^{1-\frac{m}{m-1}} \int_0^1 |\zeta'(\xi)|^{\frac{m}{m-1}}\,d \xi.
\end{equation}
Therefore, using \eqref{eq:3.12}, \eqref{eq:intmu} and \eqref{eq:inteta}, we get
\begin{equation}\label{eq:3.16}
A_2(T)\leq C T^{1+\frac{Q}{2}-\frac{m}{m-1}}.
\end{equation}
Next, we claim that
\begin{equation}
\label{eq:3.5}
\int_0^T\int_{\mathbb{R}^{K+n}} t^\theta h(z) \vartheta_T\,dz\,dt \ge C T^{\theta+1} \int_{\mathbb{R}^{K+n}} h(z)\,dz.
\end{equation}
We note that
\begin{equation}\label{eq:3.6}
\int_0^T\int_{\mathbb{R}^{K+n}} t^\theta h(z) \vartheta_T\,dz\,dt
=\left(\int_0^T t^\theta \zeta\left(\frac{t}{T}\right)^{\frac{m}{m-1}}\,dt\right)
\left(\int_{\mathbb{R}^{K+n}} h(z) \eta_Tdz\right).
\end{equation}
Now, 
\begin{equation}\label{eq:3.19}
\int_0^T t^\theta \zeta\left(\frac{t}{T}\right)^{\frac{m}{m-1}}\,dt
=T^{\theta+1} \int_0^1 \xi^\theta \zeta(\xi)^{\frac{m}{m-1}}\,d \xi.
\end{equation}
Moreover, applying the Dominated Convergence Theorem and using the assumptions on $h$, we obtain
\begin{align*}
\lim_{T\to \infty} \int_{\mathbb{R}^{K+n}} h(z)\eta_T\,dz
&=\lim_{T\to \infty}
\int_{\mathbb{R}^{K+n}}
h(z)
\omega\left(\frac{\rho(z)^2}{T}\right)^{\frac{2m}{m-1}}
\,dz\\
&=\int_{\mathbb{R}^{K+n}} h(z) \,dz>0.
\end{align*}
Consequently, for sufficiently large $T>0$, it follows that
\begin{equation}\label{eq:3.7}
\int_{\mathbb{R}^{K+n}} h(z) 
\omega\left(\frac{\rho(z)^2}{T}\right)^{\frac{2m}{m-1}}\,dz\geq \frac{1}{2} \int_{\mathbb{R}^{K+n}} h(z) \,dz.
\end{equation}
It follows from \eqref{etafunction}, \eqref{eq:3.6}, \eqref{eq:3.19} and \eqref{eq:3.7} that \eqref{eq:3.5} holds with $$C=\frac12\int_0^1 \xi^\theta \zeta(\xi)^{\frac{m}{m-1}}\,d \xi>0.$$

Hence, combining \eqref{eq:3.4}, \eqref{eq:3.9}, \eqref{eq:3.8}, \eqref{eq:3.12bis}, \eqref{eq:3.16} and \eqref{eq:3.5}, we see that
$$
C T^{\theta+1}\int_{\mathbb{R}^{K+n}} h(z) \,dz
\le C\left(A_1(T)+A_2(T)\right)
\le CT^{1+\frac{Q}{2}-\frac{m}{m-1}},
$$
which immediately implies
\begin{equation}
\label{eq:3.13}
\int_{\mathbb{R}^{K+n}} h(z) \,dz\le C T^{\frac{Q}{2}-\theta-\frac{m}{m-1}}.
\end{equation}
Since $Q-2-2\theta>0$ and
\[
1<m<\frac{Q-2\theta}{Q-2-2\theta},
\]
we have
\begin{equation}\label{eq:critical-exponent}
\frac{Q}{2}-\theta-\frac{m}{m-1}<0
\iff
m<
\frac{Q-2\theta}{Q-2-2\theta}.
\end{equation}
therefore,
\[
T^{\frac{Q}{2}-\theta-\frac{m}{m-1}}
\longrightarrow 0
\qquad\text{as }T\to\infty,
\]
and passing to the limit in \eqref{eq:3.13} yields,
$$
\int_{\mathbb{R}^{K+n}} h(z) \,dz\le 0,
$$
This contradicts the prescribed positivity condition $\int_{\mathbb{R}^{K+n}} h(z)dz>0.$
The desired conclusion in assertion~(i) of Theorem~\ref{Theorem:1.1} now follows.
\end{proof}

We record the inequality obtained in the proof of part~(i) in a general form. Let $u\in C([0,\infty),C_0(\mathbb{R}^{K+n}))$ be a global solution of \eqref{eq:1.2}, and let $\varphi\ge0$ be any test function as in Lemma~\ref{lem:weak} (with $T_*=\infty$) such that
$$
\mathcal{A}(\varphi):=\int_0^\infty\!\!\int_{\mathbb{R}^{K+n}}\varphi^{-\frac{1}{m-1}}\left(|\partial_t\varphi|^{\frac{m}{m-1}}+|\Delta_{\mathcal G}\varphi|^{\frac{m}{m-1}}\right)dz\,dt<\infty
$$
(the integrand being understood as $0$ where $\varphi=0$). Then, exactly as in \eqref{eq:3.4}, \eqref{eq:3.9} and \eqref{eq:3.8}, Lemma~\ref{lem:weak} and the $\varepsilon$-Young inequality yield
\begin{equation}\label{eq:general}
\int_0^\infty\!\!\int_{\mathbb{R}^{K+n}}t^\theta h\,\varphi\,dz\,dt\le C\,\mathcal{A}(\varphi),
\end{equation}
where $C$ depends only on $m$. If $\varphi(t,z)=\zeta_T(t)\Phi(z)$ with $\zeta_T$ as in \eqref{eq:3.2} and $\Phi\in C^2_c(\mathbb{R}^{K+n})$, $\Phi\ge0$, then by \eqref{eq:inteta},
\begin{equation}\label{eq:general-split}
\mathcal{A}(\zeta_T\Phi)\le C\,T\int_{\mathbb{R}^{K+n}}\Phi^{-\frac1{m-1}}|\Delta_{\mathcal G}\Phi|^{\frac{m}{m-1}}\,dz+C\,T^{1-\frac{m}{m-1}}\int_{\mathbb{R}^{K+n}}\Phi\,dz,
\end{equation}
while
\begin{equation}\label{eq:general-lhs}
\int_0^\infty\!\!\int_{\mathbb{R}^{K+n}}t^\theta h\,\zeta_T\Phi\,dz\,dt=c_\theta\,T^{\theta+1}\int_{\mathbb{R}^{K+n}}h\,\Phi\,dz,
\qquad c_\theta:=\int_0^1\xi^\theta\zeta(\xi)^{\frac{m}{m-1}}\,d\xi>0 .
\end{equation}
Finally, if $\chi\in C_c^\infty(\mathbb{R}^{K+n})$, $0\le\chi\le1$, and $\Phi=\chi^{\ell}$ with $\ell=\frac{2m}{m-1}$, then, writing $\Gamma(f)=\frac12(|\nabla_xf|^2+|x|^2|\nabla_yf|^2)$,
$$
\Delta_{\mathcal G}\Phi=\ell\chi^{\ell-1}\Delta_{\mathcal G}\chi+\ell(\ell-1)\chi^{\ell-2}\Gamma(\chi),
\qquad\text{so}\qquad |\Delta_{\mathcal G}\Phi|\le C\chi^{\ell-2}\ \text{on }\supp\chi,
$$
and, since $\ell\big(\frac{m}{m-1}-\frac{1}{m-1}\big)-\frac{2m}{m-1}=\ell-\frac{2m}{m-1}=0$,
\begin{equation}\label{eq:bump}
\Phi^{-\frac1{m-1}}|\Delta_{\mathcal G}\Phi|^{\frac{m}{m-1}}\le C\,\chi^{-\frac{\ell}{m-1}+(\ell-2)\frac{m}{m-1}}=C\qquad\text{on }\supp\chi .
\end{equation}

\begin{proof}[Proof of the assertion~(ii) of Theorem \ref{Theorem:1.1}]
Let $\theta>0$, $m>1$, and suppose, for contradiction, that $u\in C([0,\infty),C_0(\mathbb{R}^{K+n}))$ is a global solution of \eqref{eq:1.2}. Since $h$ is continuous and $h(z_0)>0$, there is a ball $B$ around $z_0$ on which $h>0$. Choose $\chi\in C_c^\infty(B)$ with $0\le\chi\le1$, $\chi\not\equiv0$, and set $\Phi=\chi^{2m/(m-1)}$. Then $\Phi\in C^2_c(\mathbb{R}^{K+n})$, $\Phi\ge0$, and
$$
\int_{\mathbb{R}^{K+n}}h\,\Phi\,dz>0 .
$$
Note that $\Phi$ is fixed, independently of $T$. Applying \eqref{eq:general} with $\varphi=\zeta_T\Phi$ and using \eqref{eq:general-split}, \eqref{eq:general-lhs} and \eqref{eq:bump}, we obtain
$$
c_\theta\,T^{\theta+1}\int_{\mathbb{R}^{K+n}}h\,\Phi\,dz\le C\left(T+T^{1-\frac{m}{m-1}}\right),
$$
where $C$ depends on $\Phi$ but not on $T$. Dividing by $T^{\theta+1}$ gives
$$
\int_{\mathbb{R}^{K+n}}h\,\Phi\,dz\le C\left(T^{-\theta}+T^{-\theta-\frac{m}{m-1}}\right)\longrightarrow0\qquad\text{as }T\to\infty,
$$
since $\theta>0$. This contradicts $\int h\Phi>0$, and part~(ii) of Theorem~\ref{Theorem:1.1} is proved.
\end{proof}

\begin{proof}[Proof of Theorem \ref{Theorem:zeromass}]
Let $-1<\theta<0$ and $1<m<m_0(\theta)$, and write $m'=\frac{m}{m-1}$. Suppose, for contradiction, that $u\in C([0,\infty),C_0(\mathbb{R}^{K+n}))$ is a global solution of \eqref{eq:1.2}.

 We first note that
\begin{equation}\label{eq:zm-cond}
P_\theta(m)>0\iff m'+\theta m>\frac{Q}{2}.
\end{equation}
Indeed, multiplying $m'+\theta m>\frac Q2$ by $2(m-1)>0$ gives $2m+2\theta m(m-1)>Q(m-1)$, that is, $2\theta m^2-(Q+2\theta-2)m+Q>0$. Since $1<m<m_0(\theta)$, we have $P_\theta(m)>0$, hence $m'+\theta m>\frac Q2$ and, as $\theta m<0$, also $m'>\frac Q2$, i.e. $Q-2m'<0$. Set
$$
\beta_1:=\frac{\theta m}{Q-2m'}>0,\qquad \beta_2:=\frac{m'+\theta m}{Q}>0 .
$$
Multiplying by $Q(Q-2m')<0$, the inequality $\beta_1<\beta_2$ is equivalent to $Q\theta m>(Q-2m')(m'+\theta m)$, i.e. to $0>m'\,(Q-2m'-2\theta m)$, which holds by \eqref{eq:zm-cond}. We fix $\beta\in(\beta_1,\beta_2)$, so that
\begin{equation}\label{eq:zm-beta}
\beta(Q-2m')-\theta m<0\qquad\text{and}\qquad \beta Q-m'-\theta m<0 .
\end{equation}

 Since $h$ is continuous and $h\not\equiv0$, there exists $\psi\in C_c^\infty(\mathbb{R}^{K+n})$ (a bump function localized where $h$ has a fixed sign, multiplied by $\pm1$) such that
$$
A:=\int_{\mathbb{R}^{K+n}}h\,\psi\,dz>0 .
$$
Choose $R_0\ge1$ such that $\supp h\cup\supp\psi\subset\{\rho(z)<R_0\}$. For $R>R_0$ let
$$
\theta_R(z)=\omega\!\left(\frac{\rho(z)^2}{R^2}\right)^{2m'},
$$
with $\omega$ as in \eqref{eq:3.1}; thus $\theta_R\equiv1$ on $\{\rho\le R\}\supset\{\rho<R_0\}$ and $\supp\Delta_{\mathcal G}\theta_R\subset\{R^2\le\rho^2\le2R^2\}$. For $0<\varepsilon\le\varepsilon_0:=\big(2(1+\|\psi\|_{L^\infty})\big)^{-1}$ we define
$$
\Phi=\theta_R+\varepsilon\psi .
$$
Then $\Phi\in C^2_c(\mathbb{R}^{K+n})$, $\Phi=1+\varepsilon\psi\ge\frac12$ on $\{\rho<R_0\}$ and $\Phi=\theta_R\ge0$ elsewhere. Since $\theta_R\equiv1$ on $\supp h$ and $\int h=0$,
\begin{equation}\label{eq:zm-mass}
\int_{\mathbb{R}^{K+n}}h\,\Phi\,dz=\int_{\mathbb{R}^{K+n}}h\,dz+\varepsilon A=\varepsilon A .
\end{equation}
Moreover $\Delta_{\mathcal G}\Phi=\Delta_{\mathcal G}\theta_R+\varepsilon\Delta_{\mathcal G}\psi$, where the two terms have disjoint supports (the first in $\{\rho^2\ge R^2\}$, the second in $\{\rho<R_0\}$), $\Phi=\theta_R$ on the support of the first and $\Phi=1+\varepsilon\psi\ge\frac12$ on the support of the second. Hence, by the computation leading to \eqref{eq:Q1} (with $T$ replaced by $R^2$),
\begin{equation}\label{eq:zm-lap}
\begin{aligned}
\int_{\mathbb{R}^{K+n}}\Phi^{-\frac1{m-1}}
|\Delta_{\mathcal G}\Phi|^{m'}\,dz
&= \int_{\mathbb{R}^{K+n}}\theta_R^{-\frac1{m-1}}
|\Delta_{\mathcal G}\theta_R|^{m'}\,dz \\
&\quad + \varepsilon^{m'}
\int_{\mathbb{R}^{K+n}}
\frac{|\Delta_{\mathcal G}\psi|^{m'}}
{(1+\varepsilon\psi)^{\frac1{m-1}}}\,dz \\
&\le C\left(R^{Q-2m'}+\varepsilon^{m'}\right),
\end{aligned}
\end{equation}
and, by \eqref{eq:3.10},
\begin{equation}\label{eq:zm-int}
\int_{\mathbb{R}^{K+n}}\Phi\,dz\le\int_{\mathbb{R}^{K+n}}\theta_R\,dz+\varepsilon\|\psi\|_{L^1}\le C\,R^{Q}.
\end{equation}
Here and below, $C$ is independent of $T$, $R$ and $\varepsilon$.

 Applying \eqref{eq:general} with $\varphi=\zeta_T\Phi$ and using \eqref{eq:general-split}, \eqref{eq:general-lhs}, \eqref{eq:zm-mass}, \eqref{eq:zm-lap} and \eqref{eq:zm-int}, we get
$$
c_\theta\,T^{\theta+1}\varepsilon A\le C\left(T R^{Q-2m'}+T\varepsilon^{m'}+T^{1-m'}R^{Q}\right).
$$
Dividing by $c_\theta T^{\theta+1}\varepsilon$,
\begin{equation}\label{eq:zm-final}
A\le C\left(T^{-\theta}\varepsilon^{m'-1}+\varepsilon^{-1}T^{-\theta}R^{Q-2m'}+\varepsilon^{-1}T^{-\theta-m'}R^{Q}\right).
\end{equation}
We now choose, for $T\ge1$,
$$
\varepsilon=\delta\,T^{\theta(m-1)},\qquad R=T^{\beta},
$$
where $\delta\in(0,\varepsilon_0]$ is fixed below; since $\theta<0$, we have $\varepsilon\le\delta\le\varepsilon_0$, and $R>R_0$ for $T$ large. As $m'-1=\frac{1}{m-1}$, \eqref{eq:zm-final} becomes
$$
A\le C\left(\delta^{\frac1{m-1}}+\delta^{-1}T^{\beta(Q-2m')-\theta m}+\delta^{-1}T^{\beta Q-m'-\theta m}\right).
$$
Fix $\delta$ so small that $C\delta^{\frac{1}{m-1}}\le\frac A2$. By \eqref{eq:zm-beta}, the last two terms tend to $0$ as $T\to\infty$. Hence $A\le\frac A2$, which contradicts $A>0$. This proves Theorem~\ref{Theorem:zeromass}.
\end{proof}

For Remark~\ref{rem:zeromass}~(i), note that if $h$ is not compactly supported, \eqref{eq:zm-mass} is replaced by $\int h\Phi\ge\varepsilon A-\int_{\{\rho>R\}}|h|$ (for $R\ge R_0$ with $\supp\psi\subset\{\rho<R_0\}$), and with $R=T^\beta$, $\varepsilon=\delta T^{\theta(m-1)}$ the error is at most $\frac{\varepsilon A}2$ for large $T$ provided $a\beta>|\theta|(m-1)$; since $\beta$ can be taken arbitrarily close to $\beta_2$, this is possible when $a>|\theta|(m-1)/\beta_2$.

\section{Global existence: Proof of Theorem \ref{Theorem:1.2}}\label{section:4}

We investigate the global existence of solutions to the Cauchy problem \eqref{eq:1.1} in this section. Building upon the local well-posedness result established in the  section \ref{section:2}, we obtain conditions ensuring that the local solution admits a continuation over the entire positive time interval. To prove the global existence, we shall make use of the following lemma.

\begin{lemma}\label{Lemma:4.1}
Suppose $Q = K+2n$ and $\theta\in(-1,0)$. If $m\ge \frac{Q-2\theta}{Q-2-2\theta}$, the following inequality holds:
\begin{equation}
\label{eq:4.1}
2\theta m^2-(Q+2\theta-2)m+Q<0.
\end{equation}
\end{lemma}

\begin{proof}

Since $Q-2-2\theta>0$, the assumption $m\ge\frac{Q-2\theta}{Q-2-2\theta}$ is equivalent to $(m-1)(Q-2\theta)\ge 2m$, that is,
$$
Q\ge \xi^*:=2\theta+\frac{2m}{m-1}.
$$
Define $\varrho:[\xi^*,\infty)\to\mathbb{R}$ by
\[
\varrho(\xi)=2\theta m^2-(\xi+2\theta-2)m+\xi.
\]
Then
\[
\frac{d\varrho}{d \xi}=1-m=-(m-1)<0,
\]
and hence $\varrho$ is strictly decreasing. Therefore, for every $\xi\ge \xi^*$,
\[
\varrho(\xi)\le \varrho(\xi^*).
\]
Since $-1<\theta<0$, evaluating $\varrho$ at $\xi^*$ yields
\[
\varrho(\xi^*)=2\theta m^2-2\theta m+2m-\xi^*(m-1)=2 \theta (m-1)^2<0.
\]
It follows that $\varrho(\xi)<0$ throughout the interval $[\xi^*,\infty)$. Substituting $\xi=Q$ into this inequality establishes \eqref{eq:4.1}
\end{proof}

\begin{proof}[Proof of Theorem \ref{Theorem:1.2}] Under the hypotheses of Lemma \ref{Lemma:4.1} and by \eqref{eq:1.4}, the interval
\[
I = \left(\frac{2}{Q}\max\left\{\frac{1}{m(m-1)},\theta+\frac{1}{m-1}\right\},\min\left\{\frac{2}{Q(m-1)},\frac{1}{m}\right\}\right)
\]
is non-empty. Indeed, $\frac{2}{Qm(m-1)}<\frac{2}{Q(m-1)}$ since $m>1$; $\frac{2}{Qm(m-1)}<\frac1m$ since $m\ge m^*(\theta)>1+\frac2Q$; $\frac2Q\left(\theta+\frac1{m-1}\right)<\frac{2}{Q(m-1)}$ since $\theta<0$; and $\frac2Q\left(\theta+\frac1{m-1}\right)<\frac1m$ is equivalent to \eqref{eq:4.1}. Hence there exists $q>1$ with
\begin{equation}
\label{eq:4.2}
\frac{1}{q} \in I .
\end{equation}
Moreover, we have 
\begin{equation}
\label{eq:4.3}
1\le k<d< q, 
\end{equation}
where $k$ and $d$ are defined by \eqref{eq:1.5}. Here $d<q$ follows from $\frac1q<\frac{2}{Q(m-1)}$, $k<d$ from $m(\theta+1)-\theta-1=(m-1)(\theta+1)>0$, and $k\ge1$ is equivalent to $\frac{Q(m-1)}{2}\ge m(\theta+1)-\theta$, i.e. to \eqref{eq:1.4}. Assume
$$
\gamma=\frac{1}{m-1}-\frac{Q}{2q}.
$$
Then a direct calculation using \eqref{eq:4.2} shows that
\begin{equation}
\label{eq:4.4}
\gamma >0,\qquad\gamma m<1,\qquad \gamma<-\theta
\end{equation}
and
\begin{equation}\label{eq:4.5}
\gamma-\frac{Q}{2}\left(\frac{1}{d}-\frac{1}{q}\right)
=\gamma(1-m)+1 -\frac{Q}{2q}(m-1)
=\gamma-\frac{Q}{2}\left(\frac{1}{k}-\frac{1}{q}\right)+\theta+1=0.
\end{equation}
Take $\varepsilon>0$ small enough, and introduce the set
$$
\chi=\left\{w:(0,\infty)\to L^q(\mathbb{R}^{K+n})\ \text{measurable}:\, \sup_{t>0} t^\gamma \|w(t)\|_{L^q}\le \varepsilon\right\}.
$$
(Note that elements of $\chi$ need not be bounded in $L^q$ near $t=0$, since $\gamma>0$; they belong to $L^\infty_{\mathrm{loc}}((0,\infty),L^q)$.) We equip $\chi$ with the metric
$$
\mathfrak{d}(w_1,w_2)=\sup_{t>0} t^\gamma \|w_1(t)-w_2(t)\|_{L^q},\quad w_1,w_2\in \chi.
$$
Then $\chi$, endowed with the metric $\mathfrak{d}$, forms a complete metric space. For any $w\in \chi$, define
\begin{equation}
\label{eq:4.6}
(\mathcal{T} w)(t):=\mathcal{G}_s(t)u_0+\int_0^t \mathcal{G}_s(t- \xi) |w(\xi)|^m\,d \xi +\int_0^t \xi^\theta \mathcal{G}_s(t- \xi) h\,d \xi,\quad t\ge 0.
\end{equation}
Given that $u_0\in L^d$ and $q>d$, combining \eqref{eq:2.3} with \eqref{eq:4.5}, we arrive at
\begin{equation}
\label{eq:4.7}
\|\mathcal{G}_s(t)u_0\|_{L^q}
\le k_1 t^{-\frac{Q}{2}\left(\frac{1}{d}-\frac{1}{q}\right)} \|u_0\|_{L^d}
=k_1t^{-\gamma} \|u_0\|_{L^d},\quad 0<t,
\end{equation}
where $k_1$ is the constant introduced in \eqref{eq:2.3}. As a consequence of \eqref{eq:4.2}, the exponents satisfy $q>m$. It follows from \eqref{eq:1.4} and \eqref{eq:4.5} that
\begin{equation}
\label{eq:4.8}
\begin{aligned}
\int_0^t
\left\|\mathcal{G}_s(t- \xi)|w(\xi)|^m\right\|_{L^q}\,d \xi
&\leq k_1\int_0^t
(t- \xi)^{-\frac{Q}{2q}(m-1)}
\left\||w(\xi)|^m\right\|_{L^{q/m}}\,d \xi \\
&=k_1\int_0^t
(t- \xi)^{-\frac{Q}{2q}(m-1)}
\|w(\xi)\|_{L^q}^{m}\,d \xi \\
&\leq k_1\varepsilon^m\int_0^t
\xi^{-\gamma m}(t- \xi)^{-\frac{Q}{2q}(m-1)}\,d \xi \\
&=k_1\varepsilon^m
t^{1-\gamma m-\frac{Q}{2q}(m-1)}
\int_0^1
\kappa^{-\gamma m}
(1-\kappa)^{-\frac{Q}{2q}(m-1)}\,d\kappa \\
&=k_1\varepsilon^m
t^{1-\gamma m-\frac{Q}{2q}(m-1)}
B\left(1-\gamma m,
1-\frac{Q}{2q}(m-1)\right) \\
&=k_1\varepsilon^m t^{-\gamma}
B\left(1-\gamma m,
1-\frac{Q}{2q}(m-1)\right) \\
&= k_1 \mathcal{B}_1\varepsilon^m t^{-\gamma},
\qquad t>0,
\end{aligned}
\end{equation}
where $B$ refers to the beta function and $\mathcal{B}_1:=B\left(1-\gamma m,1-\frac{Q}{2q}(m-1)\right)$. Owing to \eqref{eq:4.2} and \eqref{eq:4.4}, the quantities $1- \gamma m$ and $1- \frac{Q}{2q}(m-1)$ are positive; hence $\mathcal{B}_1$ is finite. (In the first line we used \eqref{eq:2.3} from $L^{q/m}$ to $L^q$, which requires $q/m\ge1$; this holds since $q>m$ by \eqref{eq:4.2}.) By an analogous argument, we obtain
\begin{equation}
\label{eq:4.9}
\begin{aligned}
\int_0^t \xi^\theta \left\|\mathcal{G}_s(t- \xi)h\right\|_{L^q}\,d \xi
&\le k_1\|h\|_{L^k}
\int_0^t \xi^\theta
(t- \xi)^{-\frac{Q}{2}\left(\frac1k-\frac1q\right)}d \xi \\
&= k_1\|h\|_{L^k}
\int_0^1 (t\kappa)^\theta
\bigl(t(1-\kappa)\bigr)^{-\frac{Q}{2}\left(\frac1k-\frac1q\right)}
t\,d\kappa \\
&= k_1\|h\|_{L^k}\,
t^{\theta+1-\frac{Q}{2}\left(\frac1k-\frac1q\right)}
\int_0^1 \kappa^\theta
(1-\kappa)^{-\frac{Q}{2}\left(\frac1k-\frac1q\right)}d\kappa \\
&= k_1\|h\|_{L^k}\,
t^{\theta+1-\frac{Q}{2}\left(\frac1k-\frac1q\right)}
B\left(\theta+1,
1-\frac{Q}{2}\left(\frac1k-\frac1q\right)\right) \\
&= k_1\mathcal{B}_2\,
t^{\theta+1-\frac{Q}{2}\left(\frac1k-\frac1q\right)}
\|h
\|_{L^k} \\
&= k_1\mathcal{B}_2\,t^{-\gamma}\|h\|_{L^k},
\qquad t>0,
\end{aligned}
\end{equation}
where $\mathcal{B}_2:=B\left(\theta+1,1-\frac{Q}{2}\left(\frac1k-\frac1q\right)\right)$. By \eqref{eq:4.5}, $\frac{Q}{2}\left(\frac1k-\frac1q\right)=\gamma+\theta+1$, which is positive (so $k<q$ and \eqref{eq:2.3} applies) and, by \eqref{eq:4.4}, strictly less than $1$. Together with $\theta>-1$, this shows that $\mathcal{B}_2$ is finite. Note also that $h\in C_0(\mathbb{R}^{K+n})\cap L^1(\mathbb{R}^{K+n})\subset L^k(\mathbb{R}^{K+n})$. Therefore, using \eqref{eq:4.6}, \eqref{eq:4.7}, \eqref{eq:4.8}, and \eqref{eq:4.9}, we deduce that
$$
t^\gamma \|(\mathcal{T}w)(t)\|_{L^q} \le K_*\left(\|u_0\|_{L^d}+\varepsilon^m+\|h\|_{L^k}\right),\quad t>0,
$$
where $K_*$ is a positive constant that does not depend on $\varepsilon$. We may therefore fix $\varepsilon>0$ sufficiently small to ensure that
$$
0<\varepsilon\le \left(\frac{1}{2K_*}\right)^{\frac{1}{m-1}},
$$
and subject to the conditions imposed on $u_0$ and $h$ below
$$
\|u_0\|_{L^d}+\|h\|_{L^k}\le \frac{\varepsilon}{2K_*},
$$
we have
$$
K_*\left(\|u_0\|_{L^d}+\varepsilon^m+\|h\|_{L^k}\right)\le \varepsilon.
$$
This yields $\mathcal{T}(\chi)\subset \chi$. Moreover, for $w_1,w_2\in\chi$, by \eqref{eq:2.5} and H\"older's inequality,
$$
\big\||w_1|^m-|w_2|^m\big\|_{L^{q/m}}\le m\left(\|w_1\|_{L^q}+\|w_2\|_{L^q}\right)^{m-1}\|w_1-w_2\|_{L^q}$$
$$\quad \quad \quad \quad \le m(2\varepsilon)^{m-1}\xi^{-\gamma m}\,\mathfrak{d}(w_1,w_2),
$$
so the computation in \eqref{eq:4.8} gives
$$
\mathfrak{d}(\mathcal{T}w_1,\mathcal{T}w_2)\le m\,2^{m-1}k_1\mathcal{B}_1\,\varepsilon^{m-1}\,\mathfrak{d}(w_1,w_2).
$$
Decreasing $\varepsilon$ (and correspondingly $\|u_0\|_{L^d}+\|h\|_{L^k}$) if necessary so that $$m\,2^{m-1}k_1\mathcal{B}_1\,\varepsilon^{m-1}\le\frac12,$$ the self map $\mathcal{T}: \chi\to \chi$ is a contraction. Applying the Banach fixed-point theorem to the complete metric space $(\chi,\mathfrak{d})$, we obtain a unique fixed point
\[
u\in \chi\subset L^\infty_{\mathrm{loc}}((0,\infty),L^q(\mathbb{R}^{K+n}))
\]
such that
\[
\mathcal{T}(u)=u.
\]
Therefore, u solves \eqref{eq:1.2} in the mild formulation. We shall show that
\begin{equation}
\label{eq:4.10}
u\in C([0,\infty),C_0(\mathbb{R}^{K+n})).
\end{equation}
To establish the claim, we begin by showing that $u\in C([0,T],C_0(\mathbb{R}^{K+n}))$ whenever $T>0$ is sufficiently small. Furthermore, the preceding analysis establishes uniqueness in the class
$$
\chi_T=\left\{w:(0,T)\to L^q(\mathbb{R}^{K+n})\ \text{measurable}:\, \sup_{0<t<T} t^\gamma \|w(t)\|_{L^q}\le \varepsilon\right\},
$$
for every $T>0$; indeed, all estimates above hold with $\sup_{t>0}$ replaced by $\sup_{0<t<T}$, with the same constants.

Let $\widetilde{u}$ denote the local solution to \eqref{eq:1.2} given by Theorem~\ref{Proposition:2.1}. Since $u_0\in C_0\cap L^d$, $h\in C_0\cap L^1$ and $q>d>k\ge1$ by \eqref{eq:4.3}, we have $u_0,h\in L^q$, and hence Theorem~\ref{Proposition:2.1}~(iii) ensures that $\widetilde{u}\in C([0,T_{\mathrm{ext}}),C_0(\mathbb{R}^{K+n}))\cap C([0,T_{\mathrm{ext}}),L^q)$. Consequently, $\|\widetilde{u}(t)\|_{L^q}$ remains bounded for
$t$ in a sufficiently small interval $[0,T]$. Since $\gamma>0$, we have
\[
\lim_{T\to0^+}
\sup_{0<t<T}t^\gamma\|\widetilde{u}(t)\|_{L^q}=0.
\]
Hence, by choosing $T>0$ sufficiently small, we obtain
$\sup_{0<t<T}t^\gamma
\|\widetilde{u}(t)\|_{L^q}\leq\varepsilon,$
which means that $\widetilde{u}\in\chi_T$.

Both $u$ and $\widetilde{u}$ solve the same integral equation
\eqref{eq:4.6} and belong to $\chi_T$. By the uniqueness in $\chi_T$,
we conclude that
\[
u(t)=\widetilde{u}(t),\qquad T\geq t\geq 0.
\]
since
\[
\widetilde{u}\in C([0,T],C_0(\mathbb{R}^{K+n})),
\]
we obtain
\begin{equation}
\label{eq:4.11}
u\in C([0,T],C_0(\mathbb{R}^{K+n})).
\end{equation} 
we next establish the continuity of $u$ in $C_0(\mathbb{R}^{K+n})$ on $[T, \infty)$ by means of a bootstrap argument. For $T<t$, we split
\begin{align*}
u(t)-\mathcal{G}_s(t)u_0-\int_0^t \xi^\theta \mathcal{G}_s(t- \xi)hd \xi
&=
\int_0^T \mathcal{G}_s(t- \xi)|u(\xi)|^md \xi
+\int_T^t \mathcal{G}_s(t- \xi)|u(\xi)|^md \xi\\
&=:K_1(t)+K_2(t).
\end{align*}
Since $u\in C([0,T],C_0(\mathbb{R}^{K+n}))$, it follows that
\[
|u(\xi)|^m\in C([0,T],C_0(\mathbb{R}^{K+n})).
\]
Since $K_1(t)=\mathcal{G}_s(t-T)K_1(T)$ for $t\ge T$, with $K_1(T)\in C_0(\mathbb{R}^{K+n})$, the strong continuity of the Grushin semigroup on
$C_0(\mathbb{R}^{K+n})$ (Theorem \ref{thm:2.2}) shows that
\[
K_1(t)
=
\int_0^T \mathcal{G}_s(t- \xi)|u(\xi)|^m\,d \xi
\in C([T,\infty),C_0(\mathbb{R}^{K+n})).
\]
Furthermore, the estimates used above in the construction of the fixed
point imply that
\[
K_1\in C([T,\infty),L^q(\mathbb{R}^{K+n})).
\]

On the other hand, by \eqref{eq:4.2}, we have $q>\frac{Q}{2}(m-1).$ Equivalently,
$\frac{Q}{2q}(m-1)<1.$
Hence, since
$\frac{m}{q}-\frac{1}{q}
=\frac{m-1}{q},$
we have
$\frac{Q}{2}\left(\frac{m}{q}-\frac{1}{q}\right)<1.$
Therefore, we can choose a number
$r\in(q,\infty]$, sufficiently close to $q$, such that
$\frac{Q}{2}\left(\frac{m}{q}-\frac{1}{r}\right)<1.$
Since $\|u(t)\|_{L^q}\le\varepsilon t^{-\gamma}\le \varepsilon T^{-\gamma}$ for $t\ge T$, for any
$\widetilde{T}>T$ we have
$\sup_{T\leq t\leq \widetilde{T}}
\|u(t)\|_{L^q}<\infty.$
Consequently,
\[
\sup_{T\leq t\leq \widetilde{T}}
\||u(t)|^m\|_{L^{q/m}}
=
\sup_{T\leq t\leq \widetilde{T}}
\|u(t)\|_{L^q}^{m}<\infty,
\]
and hence
\[
|u|^m\in
L^\infty\left((T,\widetilde{T}),L^{q/m}(\mathbb{R}^{K+n})\right).
\]
By the heat semigroup estimate and the choice of $r>q$ satisfying
$\frac{Q}{2}\left(\frac{m}{q}-\frac{1}{r}\right)<1,$
we obtain $K_2(t)
=
\int_T^t \mathcal{G}_s(t- \xi)|u(\xi)|^m\,d \xi
\in C([T,\widetilde{T}],L^r(\mathbb{R}^{K+n})).$ Since $\widetilde{T}>T$ is arbitrary, we conclude that $K_2\in C([T,\infty),L^r(\mathbb{R}^{K+n})).$ On the other hand, the terms $\mathcal{G}_s(t)u_0$, $\int_0^t \xi^\theta \mathcal{G}_s(t- \xi)h\,d \xi$ 
and $K_1$ belong to $C([T,\infty),C_0(\mathbb{R}^{K+n}))\cap C([T,\infty),L^q).$
Using the integral representation of the solution,
\[
u(t)
=
\mathcal{G}_s(t)u_0
+\int_0^t \xi^\theta \mathcal{G}_s(t- \xi)h\,d \xi
+K_1(t)+K_2(t),
\]
we therefore obtain
\[
u\in C([T,\infty),L^r(\mathbb{R}^{K+n})).
\]

Now the same argument can be repeated with $r$ in place of $q$.
Since $r>q$, this procedure improves the spatial integrability of the
solution at each step; moreover, the gain $\frac1{q_j}-\frac1{q_{j+1}}$ at the $j$-th step can be taken $\ge \frac{1}{2}\left(\frac{2}{Q}-\frac{m-1}{q}\right)>0$, uniformly in $j$. Hence, after finitely many iterations,
we obtain an exponent $r_p$ with $\frac{Q}{2}\cdot\frac{m}{r_p}<1$, so that we may take $r=\infty$ in the above step. Since $\mathcal{G}_s(t)$ maps $L^{r_p/m}$ boundedly into $L^\infty$ for $t>0$ and maps the dense subspace $C_c(\mathbb{R}^{K+n})$ into $C_0(\mathbb{R}^{K+n})$, it maps $L^{r_p/m}$ into $C_0(\mathbb{R}^{K+n})$, and we obtain continuity with values in
$C_0(\mathbb{R}^{K+n})$. Hence,
\begin{equation}
\label{eq:4.12}
u\in C([T,\infty),C_0(\mathbb{R}^{K+n})).
\end{equation}
Consequently, \eqref{eq:4.11} and \eqref{eq:4.12} together imply \eqref{eq:4.10}. Finally, the uniqueness in  $C([0,t],C_0(\mathbb{R}^{K+n}))$ established in Theorem \ref{Proposition:2.1} implies that the maximal solution coincides with $u$ on $[0,T_{\mathrm{ext}})$, and since $u$ is defined on $[0,\infty)$ we get $T_{\mathrm{ext}}=\infty$. This concludes the proof of Theorem \ref{Theorem:1.2}.
\end{proof}

\section*{Data availability}
No data were generated or analyzed in this study.

\section*{Conflict of interest}
The authors declare no conflicts of interest.

\section*{Author contributions}  All the authors contributed equally to the conception of the study, the development of the theoretical results, and the writing of the manuscript. All the authors read and approved the final
version of the manuscript.

\section*{Funding} The RP research is supported by the University Grants Commission (UGC), Grant No.  241620169244, New Delhi, India. AP research is supported by  NBHM project no. 2026RPMS00000211.

\section*{AI Declaration}
During the preparation of this manuscript, ChatGPT (OpenAI) was used
solely for grammatical correction and language improvement.

\end{document}